\documentclass[11pt]{amsart}
\usepackage{amsmath,amssymb,booktabs,hyperref}
\usepackage[letterpaper,left=0.90in,right=0.90in,top=0.78in,bottom=0.78in,headheight=12pt,headsep=12pt,footskip=21pt]{geometry}
\usepackage[protrusion=true,expansion=true]{microtype}
\usepackage{etoolbox}
\makeatletter
\patchcmd{\@maketitle}{\global\topskip42\p@}{\global\topskip18\p@}{}{\PackageError{compact-layout}{Title patch failed}{}}
\patchcmd{\@maketitle}{\dimen@34\p@}{\dimen@23\p@}{}{\PackageError{compact-layout}{Title spacing patch failed}{}}
\patchcmd{\abstract}{\leftmargin3pc}{\leftmargin1.5pc}{}{\PackageError{compact-layout}{Abstract patch failed}{}}
\apptocmd{\@adjustvertspacing}{%
  \abovedisplayskip=4.5pt plus 2pt minus 1.5pt\relax
  \belowdisplayskip=\abovedisplayskip
  \abovedisplayshortskip=1pt plus 1pt\relax
  \belowdisplayshortskip=3pt plus 1pt minus 1pt\relax
  \jot=2.5pt\relax
}{}{\PackageError{compact-layout}{Display spacing patch failed}{}}
\def\thm@space@setup{%
  \thm@preskip=5pt plus 2pt minus 1pt\relax
  \thm@postskip=\thm@preskip}
\makeatother
\hypersetup{colorlinks=true,linkcolor=blue,citecolor=blue,urlcolor=blue,pdftitle={Expansion estimates via double-popular-sum methods and weighted collisions}}
\newtheorem{theorem}{Theorem}[section]
\newtheorem{lemma}[theorem]{Lemma}
\newtheorem{proposition}[theorem]{Proposition}
\newtheorem{corollary}[theorem]{Corollary}

\newcommand{\R}{\mathbb R}
\newcommand{\Ea}{E_{\mathrm{aff}}}
\newcommand{\llog}{\lesssim}
\newcommand{\glog}{\gtrsim}
\newcommand{\card}[1]{\lvert #1\rvert}
\newcommand{\one}{\mathbf 1}
\newcommand{\Lcal}{\mathcal L}
\title[Double-popular sums and weighted collisions]{Expansion estimates via double-popular-sum methods and weighted collisions}
\date{}
\author{Yao Zhi}
\email{ericyao2026@gmail.com}
\begin{document}
\begin{abstract}
We establish improved expansion estimates for several classical problems in additive combinatorics. For finite real sets $A,B$ of comparable size and functions $f,g$ that are each strictly convex or strictly concave, we prove
\[
 |A+B|\,|f(A)+g(B)|\glog (|A||B|)^{75/58},
\]
improving the exponent $49/38$ of Stevens and Warren. For a finite set $Z$ in an abelian group with third-energy control $\kappa$, we obtain the logarithm-free bound
\[
 |Z-Z|\gg |Z|\kappa^{-149/248},
\]
improving Bloom's exponent $2506/4175$. For finite real sets $A$, we establish
\[
 |AA+A|\glog |A|^{436/277},\qquad |AA-AA|\glog |A|^{5/3},
\]
improving the exponent $129/85$ of Stevens and Warren and the exponent $6681/4175-\varepsilon$ obtainable from Bloom's work, respectively. Our proofs combine an asymmetric double-popular-sum method with fractional-energy, weighted collision, and incidence estimates.
\end{abstract}

\maketitle

\section{Introduction}
Throughout, all sets are finite subsets of $\R$ unless otherwise stated. We write
\[
 A\pm B=\{a\pm b:a\in A,\ b\in B\},\qquad AB=\{ab:a\in A,\ b\in B\},
\]
\[
 A/B=\{a/b:a\in A,\ b\in B\setminus\{0\}\}.
\]
Similarly, we write
\[
 AB+C=\{ab+c:a\in A,\ b\in B,\ c\in C\},
\]
\[
 A/B+C=\{a/b+c:a\in A,\ b\in B\setminus\{0\},\ c\in C\}.
\]

\subsection{Convex images}
The study of sums involving convex images goes back to Elekes, Nathanson and Ruzsa \cite{ENR}. Li and Roche-Newton \cite{LRN} proved $|A+f(A)|\glog |A|^{24/19}$ for strictly convex $f$. More generally, Stevens and Warren \cite[Theorems 6 and 18]{SW} showed that
\[
|A+B|\,|f(A)+g(B)|\glog (|A||B|)^{49/38}
\]
where $f$ and $g$ are each strictly convex or strictly concave. We obtain the following stronger bound.

\begin{theorem}\label{thm:convex}
Let $A,B\subset\R$ be finite nonempty sets, and let $f,g$ each be strictly convex or strictly concave on intervals containing $A,B$, respectively. Suppose $n=\card A\le m=\card B$. Then
\[
\card{A+B}\card{f(A)+g(B)}\glog
 (nm)^{75/58}(m/n)^{20/87}.
\]
\end{theorem}
The diagonal case $B=A$ and $g=f$ of Theorem~\ref{thm:convex} follows from the sumset bound of Zhang, Wang and Zeng \cite{ZWZ} combined with Bloom's convex control decomposition \cite{BloomControl}. Our result allows independent sets and functions, with an additional gain for unequal input sizes.

As an application, Corollary~\ref{cor:shifted-product} yields $|A(A+t)|\glog |A|^{75/58}$ for every $t\ne0$, improving the Stevens--Warren bound \cite[Corollary~10]{SW}.

\subsection{Third-energy control}
For finite subsets $P,U$ of an abelian group, write
\[
E_3(P,U)=\sum_t r_{P-U}(t)^3,
\qquad r_{P-U}(t)=|\{(p,u)\in P\times U:p-u=t\}|.
\]
A nonempty finite set $Z$ has control at most $\kappa$ if $E_3(Z,U)\le\kappa |Z|^2|U|^2$ for every finite set $U$. Bloom \cite[Theorem~1]{BloomControl} proved that, for every $\varepsilon>0$,
\[
|Z+Z|\gg_\varepsilon |Z|\kappa^{-11/19+\varepsilon},\qquad
|Z-Z|\gg_\varepsilon |Z|\kappa^{-2506/4175+\varepsilon}.
\]
Zhang, Wang and Zeng \cite[Lemma~5.1]{ZWZ} obtained
\[
|Z+Z|\glog |Z|\kappa^{-17/29}
\]
for finite real sets with control at most $\kappa$. We remove the logarithmic loss and improve Bloom's difference-set estimate.

\begin{theorem}\label{thm:control}
Let $Z$ be a nonempty finite subset of an abelian group with control at most $\kappa\in(0,1]$. Then
\[
\card{Z+Z}\gg \card Z\kappa^{-17/29},\qquad
\card{Z-Z}\gg \card Z\kappa^{-149/248}.
\]
\end{theorem}

\subsection{Three-variable expansion}
The Szemer\'edi--Trotter theorem gives $|AA+A|\gg |A|^{3/2}$ (see \cite{BloomHistory}). This exponent was successively improved by Roche-Newton, Ruzsa, Shen and Shkredov \cite{RRSS} to $3/2+2^{-222}$, by Roche-Newton and Warren \cite{RNW} to $3/2+1/194$, and by Stevens and Warren \cite[Theorem~11]{SW} to $3/2+3/170$. Their bound also applies to $AB+A$ when $|A|$ and $|B|$ are comparable.

We obtain the following bounds for $AB+A$, allowing unequal input sizes.

\begin{theorem}\label{thm:abc}
Let $A,B\subset\R$ be finite with $n=\card A$, $m=\card B$ and $n,m\ge2$. Then
\[
 \card{AB+A}\glog
 \begin{cases}
 \max\{m,\min\{\max(nm^{4/7},n^{15/16}m^{5/8}),n^{11/10}m^{1/2}\}\},&n\le m,\\
 \max\{n\sqrt m,\min(m^2,nm^{4/7})\},&n\ge m.
 \end{cases}
\]
For positive $A,B$, every nonzero real $\alpha$ and every $\sigma\in\{-1,1\}$, we also have
\[
 \card{A^\alpha B+\sigma A}\glog
 \begin{cases}
 \max\{m,nm^{53/95},n^{183/199}m^{125/199}\},&n\le m,\\
 \max\{n\sqrt m,\min(m^2,nm^{53/95})\},&n\ge m.
 \end{cases}
\]
\end{theorem}
For comparable input sizes, this gives the exponent $11/7$ for $AB+A$, improving the exponent $129/85$ of Stevens and Warren \cite[Theorem~11]{SW}.

\subsection{Products of sums}
Murphy, Roche-Newton and Shkredov \cite{MRS} developed a multiplicative-energy approach to $A(A+A)$ and $A(A-A)$. Shakan \cite[Theorem~1.14]{Shakan} used higher-energy decompositions to obtain exponents $3/2+1/46$ and $3/2+7/226$, respectively. Bloom \cite[Theorem~6]{BloomControl} obtained exponents $32/21$ and $7239/4733$, respectively. Combining the proof of Bloom's theorem with the sumset bound of Zhang, Wang and Zeng \cite[Lemma~5.1]{ZWZ} raises the exponent for $A(A+A)$ to $148/97$, up to logarithmic factors. Indeed, writing $E^{\times}_2(A)=\tau |A|^3$, the resulting bound is
\[
 |A(A+A)|\glog \max\{\tau^{-1/2}|A|^{3/2},\tau^{34/29}|A|^{46/29}\}.
\]
We improve these exponents and obtain more general bounds involving the sizes of the product and quotient sets.

\begin{theorem}\label{thm:productsums}
Let $A$ be a finite nonempty subset of $\R_{>0}$ and let $\alpha,\beta,\theta$ be nonzero real numbers. With $N=\card A$, put
\[
 M=\card{A(A^\alpha+\theta A^\beta)}.
\]
With $Q=\card{A/A}$ and $h=\min(\card{AA},Q)$, we have
\begin{equation}\label{eq:main-two}
 M\glog\max\{N^{3/2}Q^{1/18},N^{19/10}Q^{1/10}h^{-2/5}\}.
\end{equation}
For finite real $S,T$ with $S$ containing a nonzero element and $\card T\ge2$,
\[
 \card{S(T-T)}\gg\frac{\card T\card S^{3/5}}{\sqrt{\log(2+\card T)}}.
\]
For a finite real set $A$ containing a nonzero element, with $Q=\card{A/A}$ and $h=\min(\card{AA},Q)$, \eqref{eq:main-two} also holds for both $M=\card{A(A+A)}$ and $M=\card{(A+A)/A}$. Furthermore,
\[
 \card{A(A+A)}^4\card{A+A}h^2\glog\card A^{10}.
\]
\end{theorem}
Theorem~\ref{thm:feedback-new} improves the exponent for $A(A+A)$.

\subsection{Sums and differences of products}
Iosevich, Roche-Newton and Rudnev \cite{IRR} obtained the exponents $19/12$ and $49/32$ for $AA+AA$ and $AA-AA$, respectively. Rudnev and Stevens \cite{RS} improved the sum exponent to $127/80$. In earlier work \cite[Theorems~3.3, 3.4 and 4.1]{YaoFields}, we obtained exponents $214/135$ for $AA+AA$ and $6681/4175-\varepsilon$ for $AA-AA$ in characteristic zero, as well as $129/85$ for $AA+A$ and $32/21$ for $A(A+A)$. We establish the following stronger bounds.

\begin{theorem}\label{thm:four}
Let $S,X,Y\subset\R$ be finite sets, each containing a nonzero element. Put $m=\card S$, $n=\card X$ and $k=\card Y$. Then
\[
 \card{SX\pm SY}\glog m^{3/5}(nk)^{2/5}(\card{SX}\card{SY})^{1/10}.
\]
In addition, if $A,B\subset\R$ are finite with $n=\card A\ge m=\card B\ge2$, put
\[
 h=\card{AB},\qquad R=h/n,\qquad \rho=h/\sqrt{nm},
\]
\[
 M_\pm=\card{AB\pm AB},\qquad Z=(M_+^2M_-)^{1/3}.
\]
Then
\begin{equation}\label{eq:main-minus}
\begin{split}
 M_-\glog\max\{&(nm)^{5/6}\rho^{1/18},nm^{941/1436},\\
 &nm^{59/92}R^{33/322}\},
\end{split}
\end{equation}
\begin{equation}\label{eq:main-joint}
\begin{split}
 Z\glog\max\{&(nm)^{5/6}\rho^{1/18},nm^{27779/42484},\\
 &nm^{5183/8124}R^{2941/28434}\}.
\end{split}
\end{equation}
If $m\le n\le m^2$ and $C\subset\R$ is finite with $c=\card C\ge n$, then
\begin{equation}\label{eq:arbitrary-centre-main}
 \card{AB\pm C}\glog c^{3/5}n^{123/170}m^{21/34}h^{-29/85}.
\end{equation}
\end{theorem}
Taking $S=B$ and $X=Y=A$, we obtain $M_\pm\glog n^{4/5}m^{3/5}h^{1/5}$. For real sets $A,B,D,E$ of size $N\ge2$, put $H=\card{AB}/N$ and $L=\card{DE}/N$. Applying \eqref{eq:arbitrary-centre-main}, we obtain
\[
\card{AB\pm DE}\glog N^{8/5}\max(H,L)^{3/5}\min(H,L)^{-29/85}.
\]
In particular, taking $B=A$, we obtain
\[
 |AA+AA|\glog |A|^{8/5},\qquad |AA-AA|\glog |A|^{5/3}.
\]
By \eqref{eq:main-minus}, the latter bound can be strengthened by a factor of $(|AA|/|A|)^{1/18}$.

\subsection{Further estimates for a common input}
Roche-Newton \cite{RNQuotient} obtained the exponent $20/13$ for $|A/A+A|$ over the positive reals. We improve this exponent to $74/47$.

\begin{theorem}\label{thm:feedback-new}
Let $A\subset\R_{>0}$ be finite nonempty, $N=\card A$, and write
\[
 Q=\card{A/A},\qquad h=\min(\card{AA},Q).
\]
For every $\varepsilon>0$ and all nonzero $p,q,\eta,\lambda\in\R$,
put $M=\card{A(A^p+\eta A^q)}$ and $L=\card{A^p+\eta A^q}$. Then
\[
 M\gg_\varepsilon N^{279/178-\varepsilon}(Q/h)^{6/89},
\]
and
\begin{equation}\label{eq:joint-col-main}
 M^8L\gg_\varepsilon N^{3746/267-\varepsilon}(Q/h)^{8/267}.
\end{equation}
Furthermore,
\begin{align*}
 \card{AA^p+\lambda A}&\glog N^{436/277},&
 \card{AA^p+\lambda A^q}&\glog N^{3004/1925},\\
 \card{A/A+\lambda A}&\glog N^{74/47},&
 \card{A/A+\lambda A^q}&\glog N^{64/41}.
\end{align*}
The first two estimates also hold for $M=\card{A(A+A)}$ and $M=\card{(A+A)/A}$, with $L=\card{A+A}$, for finite real sets $A$ containing a nonzero element. The bound for $AA+\lambda A$ also holds for any finite nonempty real set $A$. The bound for $A/A+\lambda A$ extends to any finite real set $A$ containing a nonzero element.
\end{theorem}
Table~\ref{tab:comparison} summarizes the improvements over previous results.

\begin{table}[ht]
\centering
\small
\begin{tabular}{@{}lll@{}}
\toprule
Quantity & Previous bound & This work\\
\midrule
$\card{A+B}\card{f(A)+g(B)}$ & $(\card A\card B)^{49/38}$ \cite{SW} & $(\card A\card B)^{75/58}$\\
$\card{A(A+t)}$ ($t\ne0$) & $\card A^{49/38}$ \cite[Corollary~10]{SW} & $\card A^{75/58}$\\
$\card{Z+Z}/\card Z$ & $\kappa^{-11/19+\varepsilon}$ \cite{BloomControl}; $\kappa^{-17/29}$ \cite{ZWZ} (log loss) & $\kappa^{-17/29}$ (no log loss)\\
$\card{Z-Z}/\card Z$ & $\kappa^{-2506/4175+\varepsilon}$ \cite{BloomControl} & $\kappa^{-149/248}$\\
$\card{A(A+A)}$ & $\card A^{148/97}$ (from \cite{BloomControl,ZWZ}) & $\card A^{279/178-\varepsilon}$\\
$\card{A(A-A)}$ & $\card A^{7239/4733-\varepsilon}$ \cite{BloomControl} & $\card A^{8/5}$\\
$\card{AB+A}$ ($\card A\sim\card B$) & $\card A^{129/85}$ \cite{SW} & $\card A^{11/7}$\\
$\card{AA+A}$ & $\card A^{129/85}$ \cite{SW} & $\card A^{436/277}$\\
$\card{A/A+A}$ & $\card A^{20/13}$ \cite{RNQuotient} & $\card A^{74/47}$\\
$\card{AA+AA}$ & $\card A^{127/80}$ \cite{RS} & $\card A^{8/5}$\\
$\card{AA-AA}$ & $\card A^{6681/4175-\varepsilon}$ \cite[Theorem~3.4]{YaoFields} (also follows from \cite{BloomControl}) & $\card A^{5/3}$\\
\bottomrule
\end{tabular}
\caption{Comparison with previous bounds. Logarithmic factors
	are suppressed where present. The bounds in
	Theorem~\ref{thm:control} are logarithm-free.
	Here $\varepsilon>0$ is arbitrary.}
\label{tab:comparison}
\end{table}

Our proofs build on the double-popular-sum arguments of Rudnev and Stevens \cite{RS} and Cushman \cite[Lemma~1.7]{Cushman}. By refining the summands simultaneously and choosing popularity thresholds adaptively, we bound their $12/7$-th energies without logarithmic losses, even when the prescribed output contains only a high proportion of all representations. We combine these estimates with weighted collision and incidence bounds. For a common input, Bloom's decomposition \cite{BloomControl} permits independent additive and multiplicative refinements. For sums and differences of products, we lift entire popular layers within quotient fibres, avoiding the restriction to product labels sharing a common multiplier.

By rescaling, the bound for $AB+A$ in Theorem~\ref{thm:abc} extends to $AB+\lambda A$ for $\lambda\ne0$. For positive real sets, changes of variables also extend the corresponding bounds in Theorems~\ref{thm:abc}, \ref{thm:productsums} and~\ref{thm:feedback-new} to expressions of the forms
\[
 A^aB^b+\lambda A^c,\quad A^a(\lambda A^b+\mu A^c),\quad
 A^aA^b+\lambda A^c,\quad A^a/A^a+\lambda A^c,
\]
where all parameters are nonzero.

Section~\ref{sec:prelim} collects the preliminaries. Sections~\ref{sec:double} and~\ref{sec:control} develop the restricted-output method and establish the convex-image and control bounds. Sections~\ref{sec:affine} and~\ref{sec:quotient} develop the collision and lifting estimates used in the sum-product applications of Sections~\ref{sec:abc}--\ref{sec:four}.

\section{Notation and preliminaries}\label{sec:prelim}
We introduce the notation and collect the preliminary results needed in the subsequent sections.

We use the Vinogradov notation $\ll,\gg$ to suppress absolute
constants unless otherwise stated, and $\lesssim,\gtrsim$ to
suppress constants and logarithmic factors in the original input
sizes. We use $X\sim Y$ to mean $X\ll Y\ll X$ and $X\approx Y$
to mean $X\lesssim Y\lesssim X$.

For finite sets $P,Q$ in an abelian group, define $r_{P-Q}(t)=\#\{(p,q)\in P\times Q:p-q=t\}$ and set
\[
E_s(P,Q)=\sum_t r_{P-Q}(t)^s,\qquad E_s(P)=E_s(P,P)\quad(s\ge1).
\]
We use analogous notation for sums and products. If $P,Q\subset\R^\times$, write $E_s^\times(P,Q)=\sum_t r_{P/Q}(t)^s$ and $E_s^\times(P)=E_s^\times(P,P)$. In the additive case, $E_1(P,Q)=\card P\card Q$, and Cauchy--Schwarz gives
\begin{equation}\label{eq:mixed-energy}
\frac{\card P^2\card Q^2}{\card{P+Q}}\le E_2(P,Q)=\sum_t r_{P-P}(t)r_{Q-Q}(t).
\end{equation}
For $1\le a\le s\le b$ with $a<b$, moment interpolation yields
\[
E_s(P,Q)\le E_a(P,Q)^{(b-s)/(b-a)}E_b(P,Q)^{(s-a)/(b-a)}.
\]
For finite $A,B\subset\R^\times$, the corresponding multiplicative identity is
\[
\sum_z r_{AB}(z)^2=E_2^\times(A,B)
 =\sum_v r_{A/A}(v)r_{B/B}(v)
 \le (E_2^\times(A)E_2^\times(B))^{1/2}.
\]

For a nonempty set $P$, let $\kappa(P)$ denote its least admissible control parameter (see \cite{BloomControl}). Then $\kappa(P)\in[|P|^{-1},1]$, and monotonicity of the representation functions gives
\[
 \kappa(P')\le (|P|/|P'|)^2\kappa(P)
\]
for every nonempty $P'\subset P$.

We recall the Szemer\'edi--Trotter incidence theorem.

\begin{theorem}[Szemer\'edi--Trotter \cite{ST}]\label{thm:st}
Let $\mathcal P\subset\R^2$ be a finite point set and let $\mathcal L$ be a finite set of distinct lines. Then
\[
I(\mathcal P,\mathcal L)\ll \card{\mathcal P}^{2/3}\card{\mathcal L}^{2/3}+\card{\mathcal P}+\card{\mathcal L}.
\]
\end{theorem}

We first record the resulting rich-line bound for Cartesian grids.
\begin{lemma}\label{lem:grid-rich-lines}
Let $X,Y\subset\R$ satisfy $\card X=\card Y=N$, and let $\mathcal L$ be a finite set of distinct lines that are graphs of affine functions. For $2\le k\le N$, the number of lines in $\mathcal L$ containing at least $k$ points of $X\times Y$ is $O(N^4/k^3)$.
\end{lemma}
\begin{proof}
Let $\mathcal L_k$ denote the set of lines in question. For $k$ larger than an absolute constant, Theorem~\ref{thm:st} gives
\[
k\card{\mathcal L_k}\ll N^{4/3}\card{\mathcal L_k}^{2/3}+N^2+\card{\mathcal L_k}.
\]
Absorbing the last term yields $\card{\mathcal L_k}\ll N^4/k^3+N^2/k\ll N^4/k^3$, since $k\le N$. For bounded $k$, each line is determined by a pair of grid points, so $\card{\mathcal L_k}\ll N^4\ll N^4/k^3$. This proves the claim.
\end{proof}

We also use two results of Bloom \cite[Theorems~1 and~11]{BloomControl}. For every nonempty finite set $V\subset\R$ and every $\delta>0$,
\begin{equation}\label{eq:bloom-second-new}
 E_2(V)\ll_\delta |V|^3\kappa(V)^{27/50-\delta}.
\end{equation}
For a nonempty finite set $L\subset\R$ and a strictly convex function $f:\R\to\R$, there exist subsets $U,V\subset L$ with $|U|,|V|\ge |L|/2$ such that
\begin{equation}\label{eq:bloom-dec-new}
 \kappa(f(U))\kappa(V)\llog |L|^{-1}.
\end{equation}
Additive control is invariant under nonzero dilations; in logarithmic coordinates, multiplicative energies and control are invariant under nonzero powers of positive sets.

The next lemma bounds the full convolution directly, without decomposing the difference multiplicities dyadically.
\begin{lemma}[Weighted convolution]
Let $T$ be a nonempty finite subset of an abelian group, with $|T|=n$ and $\kappa(T)\le\kappa$. For every nonnegative finitely supported function $f$,
\begin{align}
 \|\one_T*f\|_3&\ll \kappa^{1/3}n^{2/3}\|f\|_1^{1/2}\|f\|_3^{1/2},\label{eq:convolution-mixed-norm}\\
 \|\one_T*f\|_3&\ll \kappa^{1/3}n^{2/3}\|f\|_1^{1/5}\|f\|_{12/7}^{4/5},\label{eq:convolution-fractional}\\
 \|\one_T*f\|_6&\ll \kappa^{1/6}n^{5/6}\|f\|_3.\label{eq:convolution-six}
\end{align}
\end{lemma}
\begin{proof}
Put $\mu(s)=|\{x:f(x)>s\}|$ and $C=\kappa^{1/3}n^{2/3}$. By control and Minkowski's inequality, the layer-cake representation gives
$\|\one_T*f\|_3\le C\int_0^\infty\mu(s)^{2/3}\,ds$.
For nonzero $f$ and $q>3/2$, write $A=\|f\|_1$, $B_q=\|f\|_q^q$. Split the integral at $a=(B_q/A)^{1/(q-1)}$ using $\mu(s)\le\min(A/s,B_q/s^q)$. The two integrals are bounded by $3A^{2/3}a^{1/3}$ and $B_q^{2/3}a^{1-2q/3}/(2q/3-1)$, respectively; these have the same dependence on $A,B_q$. Thus
\[
 \int_0^\infty\mu(s)^{2/3}\,ds
 \ll_q A^{2/3}a^{1/3}
 = A^{(2q-3)/(3(q-1))} B_q^{1/(3(q-1))}.
\]
Taking $q=3$ and $q=12/7$ proves \eqref{eq:convolution-mixed-norm} and \eqref{eq:convolution-fractional}, respectively.

To prove \eqref{eq:convolution-six}, let $G(a)=\int_a^\infty\mu(s)^{2/3}\,ds$.
The convolution of $\min(f,a)$ with $\one_T$ is bounded by $na$, while the convolution of $(f-a)_+$ has $3$-norm at most $CG(a)$.
Thus
\[
 |\{x:(\one_T*f)(x)>2na\}|\le C^3G(a)^3/(na)^3.
\]
Using $\|u\|_6^6=6\int_0^\infty t^5|\{x:u(x)>t\}|\,dt$ for $u=\one_T*f$ and substituting $t=2na$ gives
$\|\one_T*f\|_6^6\ll C^3n^3 I$, where
$I=\int_0^\infty a^2G(a)^3\,da$.
Integration by parts and H\"older give
\[
 I=\int_0^\infty a^3G(a)^2\mu(a)^{2/3}\,da
 \le I^{2/3}\left(\int_0^\infty a^5\mu(a)^2\,da\right)^{1/3}.
\]
There are no boundary terms because $f$ is bounded with finite support. Since
$a^3\mu(a)\le\|f\|_3^3$ and $\int_0^\infty a^2\mu(a)\,da=\|f\|_3^3/3$, we have $I\le\|f\|_3^6/3$ (also when $I=0$). Taking sixth roots proves \eqref{eq:convolution-six}. The zero function is immediate.
\end{proof}

\section{Double-popular-sum estimates and convex expansion}\label{sec:double}
We estimate the fractional energies of two summands when a prescribed set contains most of their pairwise sums. Building on Cushman's popular-sum method \cite[Lemma~1.7]{Cushman} and the variant of Zhang, Wang and Zeng \cite[Section~5]{ZWZ}, we sum collisions over all differences and choose popularity thresholds adaptively. The resulting asymmetric, logarithm-free restricted-output bounds prove Theorem~\ref{thm:convex} and supply the control estimates used next.

For finite sets $X,Y$, put $w_X(t)=r_{X-X}(t)$ and $w_Y(t)=r_{Y-Y}(t)$, and define
\[
J_X=\sum_t w_X(t)^2w_Y(t),\qquad J_Y=\sum_t w_X(t)w_Y(t)^2.
\]
By H\"older's inequality,
\[
J_X\le E_3(X)^{2/3}E_3(Y)^{1/3},\qquad
J_Y\le E_3(X)^{1/3}E_3(Y)^{2/3}.
\]

\begin{lemma}[One-step popular-sum feedback]\label{lem:one-step-popular}
Let $X,Y$ be nonempty finite sets in an abelian group, of sizes $n,m$, with $\kappa(Y)\le\kappa_Y$. Let $H$ be a finite nonempty set of size at most $M$. Suppose that each vertex of $X$ or $Y$ has at most one eighth of the opposite set as neighbours whose sum is outside $H$. Write $p=12/7$ and $F_X=E_p(X)$. For $0<\theta\le1/16$, put
\[
 P=\{s\in H:r_{X+Y}(s)\ge\theta nm/M\}.
\]
Let $R_X$ consist of $x\in X$ for which at least $3m/4$ elements of $x+Y$ belong to $P$, and define $R_Y$ symmetrically. Then $|X\setminus R_X|\le8\theta n$, $|Y\setminus R_Y|\le8\theta m$, and
\begin{align*}
 E_p(R_X)^{7/6}&\ll \theta^{-2}J_X M^2\kappa_Y^{1/2}n^{-8/5}m^{-5/2}F_X^{7/15},\\
 E_p(R_Y)^{7/6}&\ll \theta^{-2}J_Y M^2\kappa_Y^{1/2}n^{-18/5}m^{-1/2}F_X^{7/15}.
\end{align*}
The same conclusions hold after interchanging $X$ and $Y$, provided the control of $X$ is at most $\kappa_X$.
\end{lemma}
\begin{proof}
Fewer than $\theta nm$ pairs have their sum in $H\setminus P$. Every vertex outside its rich subset has more than one quarter of its neighbours outside $P$, while at most one eighth lie outside $H$. Counting neighbours whose sums lie in $H\setminus P$ gives the two size bounds. Put $g=r_{P-P}$ and $b=M/(\theta nm)$. The popularity condition gives $\one_P\le b(\one_X*\one_Y)$. Applying the popularity bound to the two factors of $g=\one_P*\one_{-P}$ gives
\[
 g\le b\one_Y*r_{X-P},\qquad
 r_{X-P}\le b\one_{-Y}*w_X.
\]
Since $\kappa(-Y)=\kappa(Y)$, \eqref{eq:convolution-six} and \eqref{eq:convolution-fractional} give
\begin{equation}\label{eq:strong-popular-differences}
 \|g\|_6\ll b^2\kappa_Y^{1/2}m^{3/2}n^{2/5}F_X^{7/15}
 =\theta^{-2}M^2\kappa_Y^{1/2}n^{-8/5}m^{-1/2}F_X^{7/15}.
\end{equation}
Indeed, $\|w_X\|_1=n^2$ and $\|w_X\|_p^{4/5}=F_X^{7/15}$.

Let $(Z,W)$ denote either $(X,Y)$ or $(Y,X)$ and write $R_Z$ for the associated rich subset. For each $d$, let $C_d$ be the collision count of the map $(z_1,z_2,w)\mapsto(z_1+w,z_2+w)$ on $Z^2\times W$ restricted by $z_1-z_2=d$. Its full collision count is $J_Z$, because equality of the two images forces $z_1-z_1'=z_2-z_2'=w'-w$. Every collision has the same difference in both triples, so $\sum_d C_d=J_Z$. For each pair in $R_Z^2$ with difference $d$, at least $|W|/2$ choices of $w$ yield two sums in $P$. Their images lie among $g(d)$ ordered pairs. Cauchy--Schwarz gives
\[
 \tfrac14|W|^2 r_{R_Z-R_Z}(d)^2\le C_d g(d).
\]
Raising to the power $p/2=6/7$ and summing, H\"older gives
\[
 E_p(R_Z)\le (4|W|^{-2})^{6/7}
 (\textstyle\sum_d C_d)^{6/7}(\textstyle\sum_d g(d)^6)^{1/7}.
\]
Consequently $E_p(R_Z)^{7/6}\le 4|W|^{-2}J_Z\|g\|_6$.
Substitution of \eqref{eq:strong-popular-differences} for each orientation proves the two bounds.
\end{proof}

\begin{lemma}[Adaptive restricted-output feedback]\label{lem:double}
Let $X_0,Y_0$ be nonempty finite sets in an abelian group of sizes $n,m$, with controls at most $\kappa_X,\kappa_Y$, respectively. Suppose $H$ is a finite set of size $M$ and at most $nm/100$ pairs in $X_0\times Y_0$ have sum outside $H$. Write $J_X^0,J_Y^0$ for the mixed third moments of the original pair, and put
\[
 B_X=J_X^0 M^2\kappa_Y^{1/2}n^{-8/5}m^{-5/2},\qquad
 B_Y=J_Y^0 M^2\kappa_Y^{1/2}n^{-18/5}m^{-1/2}.
\]
There are $X\subset X_0$, $Y\subset Y_0$ with $|X|\ge n/2$, $|Y|\ge m/2$ such that
\begin{equation}\label{eq:adaptive-asym}
 E_{12/7}(X)^{7/10}\ll B_X,\qquad E_{12/7}(Y)^{7/6}\ll B_Y B_X^{2/3}.
\end{equation}
If $Y_0=X_0$ one can take $Y=X$; if $Y_0=-X_0$ and $H=-H$, one can take $Y=-X$.
\end{lemma}
\begin{proof}
First remove every vertex that has more than one tenth of its original neighbours summing outside $H$. At most one tenth of either side is deleted. As long as the current sizes are at least $4n/5,4m/5$, each remaining vertex has at most one eighth of its current neighbours outside $H$. The controls of current sets are at most constant multiples of the original bounds, by monotonicity and the size assumption. Put $p=12/7$, and denote the current sets by $X_j,Y_j$ and $F_j=E_p(X_j)$. By Lemma~\ref{lem:one-step-popular}, taking the two rich subsets at threshold $\theta_j$ removes at most $8\theta_j n,8\theta_j m$ vertices and gives
\[
 E_p(R_X)^{7/6}\le C\theta_j^{-2} B_X F_j^{7/15},\qquad
 E_p(R_Y)^{7/6}\le C\theta_j^{-2} B_Y F_j^{7/15}.
\]
Here $C$ is absolute: the original mixed third moments bound all subsequent ones. Choose $a$ with $C/a^2\le2^{-7/6}$, and stop when $F_j\le K B_X^{10/7}$ for an absolute $K$ to be fixed. Otherwise choose $\theta_j=aB_X^{1/2}F_j^{-7/20}$ and replace the pair by $(R_X,R_Y)$. For sufficiently large $K$, this threshold is at most $1/16$, and the first inequality implies $F_{j+1}\le F_j/2$. The thresholds therefore increase by a factor of at least $2^{7/20}$ at each step. Consequently, the last threshold in any finite initial segment is at most $aK^{-7/20}$. Summing the resulting geometric bound, the deletion fraction on either side is at most
\[
 \frac{8aK^{-7/20}}{1-2^{-7/20}}\le\frac1{10}
\]
by increasing $K$. In particular, starting with sizes at least $9n/10,9m/10$, after each step the sizes remain at least $4n/5,4m/5$. The induction is therefore valid throughout the iteration. Since $F_j\ge1$ for every nonempty set, the process terminates. At the stopping step, apply the one-step lemma with $\theta=1/128$ and retain the two rich subsets. This last step removes at most a sixteenth of each current set, so their sizes are at least $3n/4,3m/4$, and in particular at least half the original sizes. The first energy is still at most $K B_X^{10/7}$ by monotonicity; the second satisfies the second estimate in \eqref{eq:adaptive-asym}, since $(10/7)(7/15)=2/3$. The symmetry claims follow because both the initial deletion and the rich-subset selection respect equality of the inputs, or reflection when $Y_0=-X_0$ and $H$ is symmetric.
\end{proof}

\begin{lemma}\label{lem:mixed}
Under the hypotheses of Lemma~\ref{lem:double}, its subsets satisfy
\begin{align}
 E_{12/7}(X)&\ll \kappa_X^{20/21}\kappa_Y^{25/21}M^{20/7}n^{32/21}m^{-5/3},\label{eq:fx}\\
 E_2(X,Y)&\ll \kappa_X^{37/54}\kappa_Y^{65/54}M^{20/9}n^{17/27}m^{4/27}.\label{eq:mixasym}
\end{align}
Moreover $E_2(X,Y)\gg n^2m^2/M$. In applications with polylogarithmic upper bounds for the controls, the corresponding losses in these estimates are polylogarithmic.
\end{lemma}
\begin{proof}
The bound $J_X^0\le E_3(X_0)^{2/3}E_3(Y_0)^{1/3}\le\kappa_X^{2/3}\kappa_Y^{1/3}n^{8/3}m^{4/3}$, inserted into the first estimate of \eqref{eq:adaptive-asym}, gives \eqref{eq:fx}. For the mixed energy, use $E_2(X,Y)=\sum_t w_X(t)w_Y(t)$, H\"older with conjugate exponents $12/7,12/5$, and the interpolation $E_{12/5}(Y)\le E_{12/7}(Y)^{7/15}E_3(Y)^{8/15}$. With $F_X=E_{12/7}(X)$ and $F_Y=E_{12/7}(Y)$, this gives
\[
 E_2(X,Y)\le F_X^{7/12} F_Y^{7/36}E_3(Y)^{2/9}
 \ll B_X^{17/18}B_Y^{1/6} E_3(Y_0)^{2/9}.
\]
Expanding the two parameters and applying the H\"older bounds for $J_X^0,J_Y^0$ gives
\[
 E_2(X,Y)\ll M^{20/9}n^{-19/9}m^{-22/9}\kappa_Y^{5/9}
 E_3(X_0)^{37/54}E_3(Y_0)^{35/54}.
\]
Substituting the original control bounds proves \eqref{eq:mixasym}. At least $|X||Y|-nm/100\gg nm$ pairs from the retained sets have their sum in $H$. Cauchy--Schwarz applied to these pairs gives the lower bound.
\end{proof}

\begin{corollary}[Asymmetric restricted-output bound]\label{cor:asymmetric-control}
Under the hypotheses of Lemma~\ref{lem:double},
\[
 |H|\gg n^{37/87}m^{50/87}\kappa_X^{-37/174}\kappa_Y^{-65/174}.
\]
The estimate with the roles of the two inputs interchanged also holds. In particular, for comparable input sizes $N$ and controls at most $\kappa$, one has $|H|\gg N\kappa^{-17/29}$.
\end{corollary}
\begin{proof}
Combine the upper and lower bounds in Lemma~\ref{lem:mixed} and take the $9/29$ power. For the other orientation, exchange the original inputs and apply the same argument.
\end{proof}

We now combine the asymmetric restricted-output estimate with Bloom's decomposition to prove the convex-image bound.
\begin{proof}[Proof of Theorem~\ref{thm:convex}]
By symmetry, assume $n=|A|\le m=|B|$. Strict convexity makes consecutive secant slopes strictly increasing, so the function is strictly monotone on a subset of at least half the points. Reflection gives the same conclusion for a strictly concave function. We may restrict $A$ and $B$ to such subsets, of sizes comparable to $n,m$. Bounded-size cases are immediate, since a strictly convex or strictly concave function has fibres of size at most two.

We apply Bloom's decomposition \eqref{eq:bloom-dec-new} separately to the two inputs. To meet the global-domain hypothesis in Bloom's theorem, extend the strictly convex data to $\mathbb R$: subtract a sufficiently small positive quadratic, interpolate the remaining data by a convex piecewise-linear function, extend linearly on the two tails, and restore the quadratic. For a concave function apply this construction to its negative. Reflection does not change additive control. Thus there are subsets $A_1,A_2\subset A$ and $B_1,B_2\subset B$, each of comparable size, such that
\[
 \kappa(A_1)\kappa(f(A_2))\lesssim n^{-1},\qquad
 \kappa(B_1)\kappa(g(B_2))\lesssim m^{-1}.
\]
The two selected companion pairs need not come from the same subsets of the original inputs.

Apply Corollary~\ref{cor:asymmetric-control}, with the full sumsets as $H$ and the actual controls, to $A_1,B_1$ and then to $f(A_2),g(B_2)$. Since their sumsets are contained in the original output sumsets, multiplication gives
\begin{align*}
 |A+B|\,|f(A)+g(B)|
 &\glog n^{74/87}m^{100/87}
 [\kappa(A_1)\kappa(f(A_2))]^{-37/174}
 [\kappa(B_1)\kappa(g(B_2))]^{-65/174}\\
 &\glog n^{185/174}m^{265/174}
 =(nm)^{75/58}(m/n)^{20/87}.
\end{align*}
\end{proof}

The convex-image estimate also gives a bound for shifted product sets.
\begin{corollary}\label{cor:shifted-product}
Let $A\subset\mathbb R$ be a finite nonempty set and $t\ne0$. Then
\[
 |A(A+t)|\glog |A|^{75/58}.
\]
\end{corollary}
\begin{proof}
Since $A(A+t)=t^2(t^{-1}A)(t^{-1}A+1)$, it suffices to treat $t=1$.
If $f$ is strictly monotone and strictly convex or strictly concave on an interval containing $X$, then its inverse has the same convexity type on the image interval. Applying Theorem~\ref{thm:convex} to the input sets $X$ and $f(X)$, with functions $f$ and $f^{-1}$, gives
\[
 |X+f(X)|^2\glog |X|^{75/29},
\]
and hence $|X+f(X)|\glog |X|^{75/58}$.

For the general set $A$, the cases $|A|\le2$ are immediate. Otherwise, after removing $0$ and $-1$, partition the remaining elements according to the three intervals determined by these two points. One part $A_0$ has $|A_0|\gg |A|$, and both $a$ and $a+1$ have constant signs on $A_0$. Let $\sigma$ be the sign of the elements of $A_0$, and put
\[
 X=\{\log|a|:a\in A_0\},\qquad
 f(x)=\log|\sigma e^x+1|.
\]
On the interval containing $X$, the function $f$ is well-defined and
\[
 f'(x)=\frac{\sigma e^x}{\sigma e^x+1},\qquad
 f''(x)=\frac{\sigma e^x}{(\sigma e^x+1)^2}.
\]
Thus $f$ is strictly monotone and strictly convex or strictly concave. Since all products in $A_0(A_0+1)$ have the same sign, taking logarithms of their absolute values preserves cardinality, and
\[
 |A(A+1)|\ge |A_0(A_0+1)|=|X+f(X)|\glog |A|^{75/58}.
\]
\end{proof}

\section{Growth under third-energy control}\label{sec:control}
We use the restricted-output estimates of Section~\ref{sec:double} to prove Theorem~\ref{thm:control}, combining moment interpolation with a mixed-energy argument. We also establish a representation-layer estimate for subsequent applications.

\begin{proof}[Proof of the sumset bound in Theorem~\ref{thm:control}]
Put $n=|Z|$, $M=|Z+Z|$ and $L_*=E_3(Z)$. By Lemma~\ref{lem:double} applied to $(Z,Z)$ with $H=Z+Z$, a subset $T\subset Z$ of size at least $n/2$ satisfies
\begin{equation}\label{eq:relativefeedback}
 E_{12/7}(T)^{7/10}\ll M^2\kappa^{1/2}n^{-41/10}L_*.
\end{equation}
The same estimate holds for a prescribed $H$ containing the sums of all but $n^2/100$ pairs, with $M=|H|$, and for the difference case $(Z,-Z)$ when $H=-H$. Write $F=E_{12/7}(T)$. Moment interpolation gives $E_2(T)\le F^{7/9}L_*^{2/9}$, and hence
\[
 \frac{n^4}{M}\ll E_2(T)\ll M^{20/9}\kappa^{5/9}n^{-41/9}L_*^{4/3}.
\]
Consequently $M\gg n^{77/29}\kappa^{-5/29}L_*^{-12/29}$, which proves the sumset assertion on using $L_*\le\kappa n^4$.
\end{proof}

For the difference-set bound, we use a mixed-energy argument adapted from Cushman \cite[Lemma 1.6 and Section 6]{Cushman}.
\begin{lemma}\label{lem:diffmixed}
Let $Z$ have size $n$ in an abelian group with $\kappa(Z)\le\kappa\le1$. Let $D=-D$ be a subset of $Z-Z$ of size $d$ such that at most $\delta n^2$ pairs in $Z^2$ have difference outside $D$, where $0\le\delta\le1/100$. Let $T\subseteq Z$ have size at least $n/2$, and write $H=E_{12/5}(T)$ and $L=E_3(T)$. Define the symmetric popular difference set
\[
 P=\{u\in D:r_{T-T}(u)\ge \card T^2/(10d)\}.
\]
Then
\begin{equation}\label{eq:diffmixed}
 \frac{n^8}{dL}\ll E_2(T,P)\ll
 \kappa^{5/9}n^{5/9}d^{49/27}H^{5/27}+\delta^{1/4}\kappa^{1/2}n^{3/2}d^{3/2}.
\end{equation}
\end{lemma}
\begin{proof}
Put $w=r_{T-T}$. At most $\delta n^2+|T|^2/10\le(4\delta+1/10)|T|^2$ pairs in $T^2$ have difference outside $P$. The union bound therefore shows that at least $(1-3(4\delta+1/10))|T|^3\gg n^3$ triples $(a,b,c)\in T^3$ have all three differences $a-b,a-c,b-c$ in $P$. The collision count of the map $(a,b,c)\mapsto(a-b,a-c)$ on all triples equals $L$: a collision is a pair of triples related by a common translation $t$, and for fixed $t$ there are $w(t)^3$ such pairs. Its image on these restricted triples is contained in the set of pairs $(u,v)\in P^2$ with $u-v\in P$. Thus
\[
 n^6\ll L\sum_{u\in P}r_{P-P}(u).
\]
Using the popularity threshold in $E_2(T,P)=\sum_u w(u)r_{P-P}(u)$ gives the lower bound in \eqref{eq:diffmixed}.

For the upper bound, let $W$ be any finite subset of the support of $r_{T-P}$, and let $\eta>0$ be such that $r_{T-P}(u)\ge\eta$ for every $u\in W$. Introduce
\[
 B(W)=\sum_{v\in D}r_{W-W}(v),\qquad Q(P)=\sum_v w(v)^2r_{P-P}(v).
\]
Write $p=|P|$ and $s=|W|$. Applying Cauchy--Schwarz to $\eta s\le\sum_{c\in P,u\in W}\one_T(c+u)$ gives
\[
 \eta^2s^2/p\le\sum_{c\in P,u,u'\in W}\one_T(c+u)\one_T(c+u').
\]
For each fixed $c\in P$, the map $(u,u')\mapsto(c+u,c+u')$ is injective and its images with $u-u'\notin D$ lie among the omitted pairs of $T^2\subset Z^2$. Thus the contribution from $u-u'\notin D$ is at most $\delta n^2p$. If it is at least half the displayed lower bound, then
\begin{equation}\label{eq:omitted-tail}
 s\ll\delta^{1/2}np/\eta.
\end{equation}
Otherwise apply Cauchy--Schwarz to the allowed pairs $(u,u')$ to obtain
\begin{equation}\label{eq:doublecsdiff}
 \eta^4s^4/p^2\ll B(W)Q(P).
\end{equation}
Indeed, the squared inner count, summed over all $u,u'$, is at most $\sum_{c,c'\in P}w(c-c')^2=Q(P)$, by expanding the square and counting the two independent translates of each pair $(c,c')$ in $T$.

Expanding one occurrence of $W$ using $\eta 1_W\le r_{T-P}$ and the symmetry of $D$ gives
\[
 \eta B(W)\le \sum_x r_{T-P}(x)r_{W-D}(x)
 =\sum_x r_{T-W}(x)r_{P-D}(x).
\]
By H\"older this is at most $E_{3/2}(T,W)^{2/3}E_3(P,D)^{1/3}$. For every finite $V$, the control and interpolation imply
\begin{equation}\label{eq:controlinterpolation}
 E_{3/2}(T,V)^{2/3}\le \kappa^{1/6}n^{5/6}\card V^{5/6}.
\end{equation}
The popularity threshold gives $\one_P\ll(d/n^2)w$. Consequently, with $h=r_{-T-D}$,
$r_{P-D}\ll(d/n^2)(\one_T*h)$. Since $\|h\|_1\le nd$ and
$\|h\|_3\le\kappa^{1/3}n^{2/3}d^{2/3}$ by control and reflection invariance, \eqref{eq:convolution-mixed-norm} yields
\[
 \|r_{P-D}\|_3\ll\kappa^{1/2}n^{-1/2}d^{11/6}.
\]
Together with \eqref{eq:controlinterpolation}, this gives
\begin{equation}\label{eq:bw}
 B(W)\ll\eta^{-1}\kappa^{2/3}n^{1/3}\card W^{5/6}d^{11/6}.
\end{equation}

To estimate $Q(P)$, apply the same popularity bound to obtain
$r_{P-P}\ll(d/n^2)(\one_T*r_{-T-P})$. By \eqref{eq:convolution-six} and control,
\[
 \|r_{P-P}\|_6\ll\frac d{n^2}\kappa^{1/6}n^{5/6}\|r_{-T-P}\|_3
 \le O(\kappa^{1/2}n^{-1/2}d^{5/3}).
\]
Applying H\"older's inequality yields the weighted-collision bound
\begin{equation}\label{eq:qp}
 Q(P)\le\|w^2\|_{6/5}\|r_{P-P}\|_6
 \ll\kappa^{1/2}n^{-1/2}d^{5/3}H^{5/6}.
\end{equation}
In the allowed-pair alternative \eqref{eq:doublecsdiff}, substitute \eqref{eq:bw} and \eqref{eq:qp} and use $\card P\le d$ to obtain
\[
 \eta^5\card W^{19/6}
 \ll \kappa^{7/6}n^{-1/6}d^{11/2}H^{5/6}.
\]
On the other hand, the third-moment estimate gives
\[
 \eta^3\card W\le \sum_{u\in W}r_{T-P}(u)^3
 \le E_3(T,P)\le\kappa n^2d^2.
\]
Apply these bounds to the superlevel sets
\[
 W_s=\{u:r_{T-P}(u)\ge s\},\qquad s>0.
\]
Put
\[
 C_0=\kappa^{7/6}n^{-1/6}d^{11/2}H^{5/6},\qquad A=C_0^{6/19},
 \qquad K=\kappa n^2d^2.
\]
By the alternative \eqref{eq:omitted-tail} and the bound obtained from \eqref{eq:doublecsdiff},
\[
 |W_s|\ll\min\{A s^{-30/19}+D_0s^{-1},Ks^{-3}\},\qquad
 D_0=\delta^{1/2}nd.
\]
Apply $\min(a+b,c)\le\min(a,c)+\min(b,c)$ and integrate the two terms separately, absorbing the absolute constants from the distribution bounds. For $0<q<2$ and $B>0$, splitting at $s=(K/B)^{1/(3-q)}$ gives
\[
 \int_0^\infty s\min(Bs^{-q},Ks^{-3})\,ds
 =\left(\frac1{2-q}+1\right) B^{1/(3-q)}K^{(2-q)/(3-q)}.
\]
Apply this identity with $(q,B)=(30/19,A)$ and $(1,D_0)$, omitting the second integral if $D_0=0$. Hence
\[
 E_2(T,P)=2\int_0^\infty s|W_s|\,ds
 \ll A^{19/27}K^{8/27}+(D_0K)^{1/2}.
\]
The second term is zero when $\delta=0$. Substitution gives the upper bound in \eqref{eq:diffmixed}.
\end{proof}

\begin{proposition}[Restricted difference growth]\label{prop:restricted-diff}
Let $Z$ be a nonempty finite subset of an abelian group, of size $n$ and control at most $\kappa\le1$. If $D\subset Z-Z$ contains the differences of all but at most $\delta n^2$ pairs in $Z^2$, where $0\le\delta\le1/100$, then, with $\xi=E_3(Z)/(\kappa n^4)$,
\[
 |D|\gg n\min\{\kappa^{-149/248}\xi^{-99/248},\
                 \kappa^{-3/5}\xi^{-2/5}\delta^{-1/10}\}.
\]
The second term is interpreted as infinite when $\delta=0$.
\end{proposition}
\begin{proof}
Replacing $D$ by $D\cup(-D)$ increases its size by at most a factor two and cannot increase the omitted mass. Put $d=|D|$ for the resulting symmetric set and $L_*=E_3(Z)$. Apply Lemma~\ref{lem:double} to $(Z,-Z)$ with $H=D$. As in \eqref{eq:relativefeedback}, we obtain $T\subset Z$ of size at least $n/2$ with $F^{7/10}\ll d^2\kappa^{1/2}n^{-41/10}L_*$, where $F=E_{12/7}(T)$. Thus
\[
 E_{12/5}(T)\le F^{7/15}L_*^{8/15}
 \ll d^{4/3}\kappa^{1/3}n^{-41/15}L_*^{6/5}.
\]
Substitute this in Lemma~\ref{lem:diffmixed}, using $E_3(T)\le L_*$ in the lower bound. It follows that
\[
 \frac{n^8}{dL_*}\ll\kappa^{50/81}n^{4/81}d^{167/81}L_*^{2/9}
             +\delta^{1/4}\kappa^{1/2}n^{3/2}d^{3/2}.
\]
One of the two terms on the right must dominate. In the first case $d^{248/81}\gg n^{644/81}\kappa^{-50/81}L_*^{-11/9}$; in the second case $d^{5/2}\gg\delta^{-1/4}\kappa^{-1/2}n^{13/2}L_*^{-1}$ (which can occur only if $\delta>0$). The respective alternatives are
\[
 d\gg n^{161/62}\kappa^{-25/124}L_*^{-99/248},\qquad
 d\gg n^{13/5}\kappa^{-1/5}L_*^{-2/5}\delta^{-1/10}.
\]
Substituting $L_*=\xi\kappa n^4$ proves the assertion.
\end{proof}

Taking $D=Z-Z$ and $\delta=0$ in Proposition~\ref{prop:restricted-diff} proves the difference-set bound in Theorem~\ref{thm:control}. The same argument gives the following logarithm-free refinements in terms of the actual third energy:
\[
 |Z+Z|\gg n\kappa^{-17/29}\xi^{-12/29},\qquad
 |Z-Z|\gg n\kappa^{-149/248}\xi^{-99/248},\qquad
 \xi=\frac{E_3(Z)}{\kappa n^4}.
\]

\begin{lemma}[Significant representation layers]\label{lem:significant-restricted}
Let $X,Y$ be finite nonempty subsets of an abelian group with $|X|,|Y|\sim N$ and controls at most $\kappa$. There is a dyadic layer of $r_{X+Y}$ of size $p$ and multiplicity $\nu$ such that
\[
 p\nu\gg \frac{N^2}{\log(2+N)},\qquad p\gg \frac{N\kappa^{-17/29}}{\log(2+N)}.
\]
If $Y=-X$, the second estimate improves to $p\gg N\kappa^{-3/5}/\log(2+N)$.
\end{lemma}
\begin{proof}
For each nonempty dyadic layer $P_j=\{s:2^j\le r_{X+Y}(s)<2^{j+1}\}$, retain the layer when $2^j|P_j|\ge c|X||Y|/\log(2+N)$, where $c>0$ is a sufficiently small absolute constant. Each discarded layer accounts for fewer than $2c|X||Y|/\log(2+N)$ pairs. Since $r_{X+Y}\le\min(|X|,|Y|)$, there are $O(\log(2+N))$ such layers. The union of the retained layers therefore contains the sums of all but at most $|X||Y|/100$ pairs. Apply Corollary~\ref{cor:asymmetric-control}, or Proposition~\ref{prop:restricted-diff} for $Y=-X$, to this union. In the latter case $149/248>3/5$, and $\xi\le1$, so the restricted difference lower bound is $\gg N\kappa^{-3/5}$. The largest retained layer has size at least the union's size divided by the number of layers, and it carries the required mass by construction.
\end{proof}

\section{Popular products, fractional energies and weighted collisions}\label{sec:affine}
In this section, we develop the energy and collision estimates needed for the subsequent sum-product applications.

\subsection{Popular-product control}
The first lemma converts large product multiplicity into an additive-control bound.
\begin{lemma}\label{lem:prodcontrol}
Let $P,Q\subset\R^\times$ be finite nonempty sets, and let $Z\subset PQ$ satisfy $r_{PQ}(z)\ge\tau$ for every $z\in Z$, where $\tau\ge1$. Then, for every finite $U\subset\R$,
\[
E_3(Z,U)\ll \log(2+\card Z)\frac{\card P^2\card Q^2}{\tau^3}\card U^2.
\]
\end{lemma}
\begin{proof}
If $Z$ or $U$ is empty there is nothing to prove. By interchanging $P,Q$, assume $a=\card P\ge b=\card Q$, and put $z=\card Z$, $u=\card U$. We have $\tau\le b$ and $\tau z\le ab$. For $D_k=\{d:r_{Z-U}(d)\ge k\}$, every representation $z_0-u_0=d$ gives at least $\tau$ incidences between points $(p,u_0)\in P\times U$ and lines $y=qx-d$ with $(q,d)\in Q\times D_k$. These lines are distinct. The total incidence count is therefore at least $\tau k\card{D_k}$. By Theorem~\ref{thm:st},
\[
\tau k\card{D_k}\ll (ab u\card{D_k})^{2/3}+au+b\card{D_k}.
\]
For $k\ge Cb/\tau$, with a sufficiently large absolute $C$, absorb the last term. If $D_k\ne\varnothing$, then $k\le\min(z,u)$ and $k^2\le zu\le ab u/\tau$. One of the remaining terms is $\gg\tau k\card{D_k}$. The first gives $k^3\card{D_k}\ll (ab)^2u^2/\tau^3$ and the second gives $k^3\card{D_k}\ll au k^2/\tau$. Combining, we obtain
\begin{align*}
k^3\card{D_k}&\ll (ab)^2 u^2/\tau^3+au k^2/\tau\\
&\ll (ab)^2u^2/\tau^3,
\end{align*}
where the second term is bounded using $\tau\le b$. Summing the high dyadic layers costs at most $O(\log(2+z))$. For the representations of multiplicity below $Cb/\tau$, the third-moment contribution is at most $(Cb/\tau)^2zu\ll (ab)^2u^2/\tau^3$, using $\tau z\le ab$, $b\le a$ and $u\ge1$. This proves the assertion.
\end{proof}

\subsection{Fractional energy under multiplicative output constraints}
We next bound fractional energies in terms of the size of a multiplicatively enlarged sumset.
\begin{lemma}\label{lem:outputcontrol}
Let $S\subset\R^\times$ and $Z\subset\R$ be finite and nonempty, with $Z$ containing a nonzero element. Write $m=\card S$ and $M=\card{SZ}$. Then for every finite $U\subset\R$,
\[
 E_3(Z,U)\llog M^2m^{-1}\card U^2.
\]
\end{lemma}
\begin{proof}
Each $z\in Z\setminus\{0\}$ has $m$ distinct representations $z=(sz)s^{-1}$ with factors in $S(Z\setminus\{0\})$ and $S^{-1}$. Apply Lemma~\ref{lem:prodcontrol}. If $0\in Z$, the cube of the representation function is bounded by four times the sum of the cubes of the two parts; the contribution of the singleton is $\card U$. This is absorbed because $M\ge m$.
\end{proof}

\begin{lemma}\label{lem:fractionaloutput}
Let $S\subset\R^\times$ and $X,Y\subset\R$ be finite and nonempty, with $X+Y$ containing a nonzero element. Put $m=\card S$, $k=\card Y$, $L=\card{X+Y}$ and $M=\card{S(X+Y)}$. Write $J_X=\sum_t r_{X-X}(t)^2r_{Y-Y}(t)$. Then
\begin{equation}\label{eq:fractionaloutput}
 E_{3/2}(X)^{2/3}\llog J_X^{1/2}k^{-1}m^{-1/6}(LM)^{1/3}.
\end{equation}
The bound for $Y$ follows by interchanging $X$ and $Y$.
\end{lemma}
\begin{proof}
Put $Z=X+Y$. For any finite $D$, H\"older and Lemma~\ref{lem:outputcontrol} give
\begin{align*}
 H_Z(D):=\sum_{d\in D}r_{Z-Z}(d)&=\sum_{z\in Z}r_{Z-D}(z)\\
 &\le L^{2/3}E_3(Z,D)^{1/3}\\
 &\llog (LM)^{2/3}m^{-1/3}\card D^{2/3}.
\end{align*}
Choose a dyadic layer $D$ of $r_{X-X}$, with multiplicity $\Delta$, such that $E_{3/2}(X)\approx\card D\Delta^{3/2}$. There are at least $k\card D\Delta$ triples $(x_1,x_2,y)$ with $x_1-x_2\in D$. The image set $(x_1+y,x_2+y)$ has size at most $H_Z(D)$. The unrestricted collision count is $J_X$, since equality of images is equivalent to $x_1-x_1'=x_2-x_2'=y'-y$. Cauchy--Schwarz gives
\[
 k^2\card D^2\Delta^2\le J_XH_Z(D).
\]
Substituting the bound for $H_Z(D)$ and using $\card D^{4/3}\Delta^2\approx E_{3/2}(X)^{4/3}$, we obtain \eqref{eq:fractionaloutput}.
\end{proof}

\begin{lemma}[Two-factor feedback]\label{lem:twofactor}
Let $S\subset\R^\times$ and $X,Y\subset\R$ be finite nonempty sets, and suppose $S(X+Y)\subset H$, where $M=\card H$. Put $k=\card Y$, $Q=\card{S/S}$ and $J_X=\sum_t w_X(t)^2w_Y(t)$, where $w_X=r_{X-X}$ and $w_Y=r_{Y-Y}$. Let $D\subset X-X$ be a difference layer of size $d$ and multiplicity $\Delta$. If $M\lesssim Qd\lesssim M^4$, then
\begin{equation}\label{eq:twofactor}
 d^{2/3}\Delta\llog J_X^{1/2}k^{-1}Q^{-1/6}M^{2/3}.
\end{equation}
\end{lemma}
\begin{proof}
For each $q\in S/S$, choose $s_q,t_q\in S$ such that $s_q/t_q=q$. Map the at least $kd\Delta$ triples $(x_1,x_2,y)$ with $x_1-x_2\in D$ to $(u,v)=(s_q(x_1+y),t_q(x_2+y))$. The unrestricted collision count is $J_X$, since equality of the images is equivalent to $x_1-x_1'=x_2-x_2'=y'-y$. Thus there are at least $k^2d^2\Delta^2/J_X$ distinct image points for each $q$. They belong to $H^2$ and lie on the lines $u=qv+s_qd'$ with $d'\in D$. These $Qd$ lines are distinct, and each image point determines a unique line for its fixed $q$. The incidence lower bound is $Qk^2d^2\Delta^2/J_X$. By Theorem~\ref{thm:st} the upper bound is $O(M^{4/3}(Qd)^{2/3}+M^2+Qd)$. More explicitly, before imposing either size condition we obtain
\[
 (d^{2/3}\Delta)^2\ll \frac{J_X}{k^2}\left(M^{4/3}Q^{-1/3}+\frac{M^2}{Qd^{2/3}}+d^{1/3}\right).
\]
The ratio of the point term to the main term in the incidence estimate is $(M/(Qd))^{2/3}$, and the ratio of the line term to the main term is $(Qd/M^4)^{1/3}$. Thus the stated size conditions absorb both terms up to logarithms and prove \eqref{eq:twofactor}.
\end{proof}

\begin{lemma}[Weighted incidence]\label{lem:weighted-incidence}
Let $C\subset\mathbb R$, $c=|C|$, and let $a,b$ be nonnegative finitely supported weights on $\mathbb R^\times$ and $\mathbb R$, respectively. Let $L_a,L_b$ be one plus the numbers of nonempty dyadic levels of $a,b$. Then
\[
 \sum_{v,d}a(v)b(d)w_C(vd)
 \ll (L_aL_b)^{1/3}c^{4/3}\|a\|_{3/2}\|b\|_{3/2}
       +L_a c\|a\|_\infty\|b\|_1+L_b c\|a\|_1\|b\|_\infty.
\]
In the representation-function applications below, the numbers of dyadic levels are logarithmic in the original input sizes.
\end{lemma}
\begin{proof}
For dyadic layers $V,D$ of $a,b$ with respective weights $\rho,\Delta$, the sum $\sum_{v\in V,d\in D}w_C(vd)$ counts incidences between $D\times C$ and the lines $y=-vx+c_1$, with $(v,c_1)\in V\times C$. The slope and intercept determine the line uniquely, including when $0\in D$. By Theorem~\ref{thm:st}, the sum is
\[
\ll c^{4/3}|V|^{2/3}|D|^{2/3}+c|D|+c|V|.
\]
Multiply by $O(\rho\Delta)$ and sum over the layers. H\"older bounds the main term by
$(L_aL_b)^{1/3}c^{4/3}\|a\|_{3/2}\|b\|_{3/2}$. For the point term use
$\sum_V\rho\le L_a\|a\|_\infty$ and $\sum_D\Delta|D|\le\|b\|_1$; for the line term use
$\sum_V\rho|V|\le\|a\|_1$ and $\sum_D\Delta\le L_b\|b\|_\infty$.
\end{proof}

\begin{lemma}[Common-centre collision identity]\label{lem:common-centre-collision}
Let $T,C\subset\mathbb R$ be finite, and let $\alpha,\beta,\lambda\ne0$. The map
\[
 (t_1,t_2,u)\longmapsto(\alpha(t_1+\lambda u),\beta(t_2+\lambda u))
\]
has collision count
\[
 J_\lambda(T,C)=\sum_d w_T(d)^2w_C(d/\lambda).
\]
On the restricted domain $t_1-t_2\in D$, its image $\Omega$ satisfies
\[
 J_\lambda(T,C)|\Omega|\ge |C|^2\left(\sum_{d\in D}w_T(d)\right)^2.
\]
The unrestricted collision count is unchanged if the second coordinate is replaced by $\beta(t_2-\lambda u)$.
\end{lemma}
\begin{proof}
Equality of two images is equivalent to
$t_1-t_1'=t_2-t_2'=\lambda(u'-u)$, which gives the collision identity. With the opposite sign in the second coordinate, the second difference is negated; the count is unchanged because $w_T$ is even. The restricted domain has $|C|\sum_{d\in D}w_T(d)$ inputs, so Cauchy--Schwarz gives the image bound.
\end{proof}

\subsection{Weighted collisions and affine energies}
We now estimate two collision moments: the first controls direct expansion, and the second gives the affine-group energy.

For finite nonempty $S\subset\R^\times$ and $X\subset\R$, put $m=\card S$, $n=\card X$, $R(v)=r_{S/S}(v)$ and $w(d)=r_{X-X}(d)$. For $\theta\in\{1,2\}$ define
\[
 W_\theta(S,X)=\sum_v R(v)^\theta E_2(X,vX),
\]
where the sum is over $S/S$. By the mixed-energy identity and the symmetry of $R$, this can also be written as $\sum_{v,d}R(v)^\theta w(d)w(vd)$; the inner sum is invariant under replacing $v$ by $v^{-1}$.
\begin{lemma}\label{lem:weightedgeneral}
\[
 W_\theta(S,X)\llog n^{4/3}E_{3\theta/2}^\times(S)^{2/3}E_{3/2}(X)^{2/3}
 +n^3m^\theta+n^2E_\theta^\times(S),\quad \theta\in\{1,2\}.
\]
\end{lemma}
\begin{proof}
Apply Lemma~\ref{lem:weighted-incidence} with $C=X$, $a(v)=r_{S/S}(v)^\theta$ and $b(d)=w_X(d)$. The three terms are exactly those displayed, since
$\|a\|_{3/2}=E_{3\theta/2}^\times(S)^{2/3}$,
$\|b\|_{3/2}=E_{3/2}(X)^{2/3}$,
$\|a\|_1=E_\theta^\times(S)$,
$\|a\|_\infty\le m^\theta$,
$\|b\|_1=n^2$ and $\|b\|_\infty=n$.
\end{proof}

\begin{lemma}[Collinear second moment]
Let $X\subset\R$ be finite with $|X|=n$, and let $U\subset\R^\times$ be finite. Then
\[
 \sum_{v\in U}E_2(X,vX)^2\ll n^6\log(2+n)+|U|n^4.
\]
In particular, for $|S|,|X|\le N$,
\begin{equation}\label{eq:colweighted}
 W_1(S,X)\ll N^3 E_2^\times(S)^{1/2}\sqrt{\log(2+N)}.
\end{equation}
\end{lemma}
\begin{proof}
Put $t(v,u)=r_{X-vX}(u)$. The lines $y=vx+u$ of richness at least two on $X\times X$ contribute $O(n^4\log(2+n))$ to the sum of their cubed richnesses, by Lemma~\ref{lem:grid-rich-lines}. The singleton lines contribute at most $|U|n^2$, since $\sum_u t(v,u)=n^2$ for each slope. Cauchy--Schwarz gives $E_2(X,vX)^2\le n^2\sum_u t(v,u)^3$. Summing proves the first estimate. With $U=S/S$, use $|U|\le N^2$ and apply Cauchy--Schwarz to $\sum_v r_{S/S}(v)E_2(X,vX)$ to obtain \eqref{eq:colweighted}.
\end{proof}
\begin{lemma}\label{lem:directcollision}
For finite nonempty sets $S\subset\R^\times$ and $X,Y\subset\R$, let $C(S;X,Y)$ count the ordered sextuples satisfying $s(x+y)=s'(x'+y')$. Then
\[
 C(S;X,Y)\le\sqrt{W_1(S,X)W_1(S,Y)},\qquad
 \card{S(X+Y)}\ge\frac{\card S^2\card X^2\card Y^2}{C(S;X,Y)}.
\]
\end{lemma}
\begin{proof}
Fixing $v=s'/s$, we can rewrite the equation as $x-vx'=vy'-y$. Its number of solutions in $X^2\times Y^2$ is at most $E_2(X,vX)^{1/2}E_2(Y,vY)^{1/2}$ by Cauchy--Schwarz on the difference variable. Sum with weight $R(v)$ and apply Cauchy--Schwarz once more. The second assertion is Cauchy--Schwarz on the representation function of the output.
\end{proof}

Define two affine families
\begin{align*}
 \Lcal(S,X)&=\{t\mapsto at+c:a\in S,c\in X\},\\
 \mathcal H(S,X)&=\{t\mapsto a(t+c):a\in S,c\in X\}.
\end{align*}
All maps are invertible and the parametrisations are injective. For any finite family $\mathcal G$ of invertible affine maps, write $\Ea(\mathcal G)=\sum_u r_{\mathcal G}(u)^2$, where $r_{\mathcal G}(u)=\#\{(g,h)\in\mathcal G^2:g^{-1}h=u\}$. The affine-energy estimates below build on work of Petridis, Roche-Newton, Rudnev and Warren \cite{PRRW}; see also \cite{RNW,SW}.
\begin{lemma}\label{lem:affweighted}
One has the exact identity
\[
 \Ea(\Lcal(S,X))=\Ea(\mathcal H(S,X))=W_2(S,X).
\]
In particular, if $\card S,\card X\le N$, then
\[
\Ea(\Lcal(S,X))=\Ea(\mathcal H(S,X))\lesssim
 N^{4/3}E_3^\times(S)^{2/3}E_{3/2}(X)^{2/3}+N^5.
\]
\end{lemma}
\begin{proof}
Inversion takes $\Lcal(S,X)$ bijectively to $\mathcal H(S^{-1},-X)$. In any group the energy counting $g^{-1}h=(g')^{-1}h'$ is invariant under inversion, since this equation is equivalent to $g'g^{-1}=h'h^{-1}$ and the four variables may be permuted. For the shear family $\mathcal H(S,X)$, the quotient of $t\mapsto a(t+c)$ and $t\mapsto b(t+d)$ is $t\mapsto vt+vd-c$ with $v=b/a$. Its multiplicity is $R(v)r_{vX-X}(u)$ at intercept $u$, so the energy is $W_2(S,X)$. Since the ratio representation function of $S^{-1}$ agrees with that of $S$ and reflection preserves the mixed energies, the identity for $\Lcal$ follows. Apply Lemma~\ref{lem:weightedgeneral} with $\theta=2$ and $E_2^\times(S)\le N^3$.
\end{proof}

\begin{lemma}\label{lem:afftransfer}
Let $\mathcal G$ be any finite nonempty family of distinct invertible real affine maps with $\card{\mathcal G}=\ell$, and let $B\subset\R$ be finite nonempty of size $m$. Then
\[
 \card{\mathcal G(B)}\gg\min\{m^2,\ell^{4/3}m^{2/3}\Ea(\mathcal G)^{-1/3}\}.
\]

\end{lemma}
\begin{proof}
For $u$ an affine map, write $r_B(u)=\#\{b\in B:u(b)\in B\}$, and put $M=\card{\mathcal G(B)}$. Cauchy--Schwarz gives $\ell^2m^2/M\le C:=\sum_u r_{\mathcal G}(u)r_B(u)$. For $H\ge2$, Lemma~\ref{lem:grid-rich-lines} yields $\sum_{u:r_B(u)>H}r_B(u)^2\ll m^4/H$. The low-multiplicity part of $C$ is at most $\ell^2 H$, and Cauchy--Schwarz bounds the high part by $\Ea(\mathcal G)^{1/2}m^2H^{-1/2}$.
Take $H=\max\{2,(\Ea(\mathcal G)m^4/\ell^4)^{1/3}\}$. Then $C\ll \ell^2+\ell^{2/3}m^{4/3}\Ea(\mathcal G)^{1/3}$. Rearrangement gives the assertion. The same proof covers $m=1$ using the empty high part.
\end{proof}

\subsection{Averaged collisions and fractional-moment feedback}
The next estimates average collision counts over a multiplier set and connect them to the size of an affine image. Write $w_Z(d)=r_{Z-Z}(d)$ and, in this and the subsequent sections, $F(Z)=E_{3/2}(Z)^{2/3}$.

\begin{lemma}\label{lem:avg}
Let $B\subset\mathbb R^\times$, $C,T\subset\mathbb R$ be finite nonempty sets with sizes $m,c,n$. For $j=1,2$, set
\[
 J_j(B;C,T)=\sum_{b\in B,d}w_T(d)^j w_C(bd).
\]
Then
\[
J_j(B;C,T)\llog c^{4/3}m^{2/3} E_{3j/2}(T)^{2/3}
       +cE_j(T)+cmn^j.
\]
In particular, $J_1=\sum_b E_2(C,bT)$.
\end{lemma}
\begin{proof}
Apply Lemma~\ref{lem:weighted-incidence} with $a=\mathbf 1_B$, $b=w_T^j$. Then
$\|a\|_{3/2}=m^{2/3}$, $\|a\|_1=m$, $\|a\|_\infty=1$,
$\|b\|_{3/2}=E_{3j/2}(T)^{2/3}$,
$\|b\|_1=E_j(T)$ and $\|b\|_\infty\le n^j$.
\end{proof}

\begin{lemma}\label{lem:feedback}
With $B,C,T,m,c,n$ as in Lemma~\ref{lem:avg}, suppose $BT+C\subset H$, $M=|H|\ge m$, and put $J=J_2(B;C,T)$. Then
\begin{equation}\label{eq:feedback}
 F(T)\llog \frac{J^{1/2}M^{2/3}}{cm^{2/3}}+
 \frac{J^{1/3}n^{2/3}M^{1/3}}{c^{2/3}m^{2/3}}.
\end{equation}
If $M\ge n$ and $n\le m^2$, the first term alone suffices.
\end{lemma}
\begin{proof}
Choose a dyadic layer $D$ (possibly containing zero) of size $d_0$ and multiplicity $\Delta$ with $F(T)\approx d_0^{2/3}\Delta$. For fixed $b$, the triples $(t_1,t_2,a)$ with $t_1-t_2\in D$ map to $(bt_1+a,bt_2+a)\in H^2$. There are at least $cd_0\Delta$ triples. By Lemma~\ref{lem:common-centre-collision}, their collision count is at most $J_b=\sum_d w_T(d)^2w_C(bd)$. Their image lies among at most $U_b=\sum_{d\in D}w_H(bd)$ pairs. Thus $cd_0\Delta\le (J_bU_b)^{1/2}$. Summing and applying Cauchy--Schwarz gives
\[
 m^2c^2d_0^2\Delta^2\le J\sum_b U_b.
\]
The sum $\sum_bU_b$ counts incidences between $D\times H$ and the distinct lines $y=bx+h$, with $b\in B$ and $h\in H$. This description also includes incidences on the vertical axis when $0\in D$. By Theorem~\ref{thm:st},
\[
 \sum_bU_b\ll M^{4/3}m^{2/3}d_0^{2/3}+Md_0+Mm.
\]
The last term is absorbed by the main term because $M\ge m$ and $d_0\ge1$. The main term gives the first term of \eqref{eq:feedback}. If $Md_0$ dominates, then $d_0\Delta^2\ll J M/(m^2c^2)$. Combine this with $d_0\Delta\le n^2$ and take cube roots to obtain the second term. Finally $d_0\le n^2\le nm^2\le Mm^2$ in the specified size range, so $Md_0$ is also absorbed there.
\end{proof}

\begin{theorem}[Effective third-energy bound]\label{thm:effective-energy}
Let $B\subset\R^\times$ and let $C,T\subset\R$ be finite nonempty sets, with $|B|=m$, $|T|=n$, and $|C|=c$. Suppose $T$ contains a nonzero element, and put
\[
 K_{\rm eff}=\max\left\{E_3(T),\frac{n^6}{c^2m^4},
 n^3\sqrt{\frac mc}\right\}.
\]
Then
\[
 |BT+C|\glog
 \min\left\{m^{2/5}c^{3/5}n^{6/5}K_{\rm eff}^{-1/5},mc,cn\right\}.
\]
\end{theorem}
\begin{proof}
Write $M=|BT+C|$ and $J=J_2(B;C,T)$. Since $T$ contains a nonzero element, $M\ge m$. Lemma~\ref{lem:avg} with $j=2$, together with $E_2(T)\le nE_3(T)^{1/2}$, gives
\[
 J\llog c^{4/3}m^{2/3}K_{\rm eff}^{2/3}
 +cnK_{\rm eff}^{1/2}+cmn^2.
\]
The two auxiliary lower bounds in $K_{\rm eff}$ absorb the last two terms, so
\[
 J\llog c^{4/3}m^{2/3}K_{\rm eff}^{2/3}.
\]
By Cauchy--Schwarz, $mc^2n^2/M\le J_1(B;C,T)$. Lemma~\ref{lem:avg} with $j=1$ and Lemma~\ref{lem:feedback} therefore imply
\[
\begin{aligned}
 \frac{mc^2n^2}{M}\llog{}&
 c m^{1/3}K_{\rm eff}^{1/3}M^{2/3}
 +c^{10/9}m^{2/9}n^{2/3}K_{\rm eff}^{2/9}M^{1/3}\\
 &+cn^2+cmn.
\end{aligned}
\]
Comparing the left-hand side with each term on the right gives
\[
 M\glog\min\left\{
 m^{2/5}c^{3/5}n^{6/5}K_{\rm eff}^{-1/5},
 m^{7/12}c^{2/3}nK_{\rm eff}^{-1/6},mc,cn\right\}.
\]
The second entry is no smaller than the first, because
\[
 \left(\frac{m^{7/12}c^{2/3}nK_{\rm eff}^{-1/6}}
 {m^{2/5}c^{3/5}n^{6/5}K_{\rm eff}^{-1/5}}\right)^{30}
 =\frac{m^{11/2}c^2K_{\rm eff}}{n^6}\ge m^{3/2}\ge1.
\]
\end{proof}

\subsection{Popular-product graphs}
We finish this section with a refinement for a prescribed significant product layer, which will be used in the quotient-lifting arguments.

Let $S,X\subset\R^\times$ be nonempty, with sizes $m,n$. Dyadic pigeonholing gives a product layer $P\subset SX$ of size $p$ and multiplicity scale $\nu$ with $p\nu\gg mn/\log(2+\min(m,n))$. The estimates below hold for every prescribed layer with $p\nu\glog mn$. Since $\nu\le\min(m,n)$, we have $p\glog\max(m,n)$. Lemma~\ref{lem:prodcontrol} gives, uniformly for every finite $U$,
\begin{equation}\label{eq:popular-product-control}
 E_3(P,U)\lesssim \frac{p^3}{mn}|U|^2.
\end{equation}
Put $d_x=\#\{s\in S:sx\in P\}$ and $D=\sum_{x\in X}d_x$. Then $p\nu\le D<2p\nu$ and $d_x\le m$. The set $T=\{x\in X:d_x\ge D/(2n)\}$ satisfies $m|T|\ge D/2$, so $|T|\glog n$ and $d_x\glog m$ for every $x\in T$. Each $x\in T$ has at least $d_x$ representations in $PS^{-1}$. Applying Lemma~\ref{lem:prodcontrol} with these factors and using $|T|\le n$ yields
\[
 E_3(T)\lesssim p^2n^2/m.
\]
If $p\nu\ge mn/K$ for $K\ge1$, the implicit loss in both energy estimates is at most $O(K^3\log(2+m+n))$, uniformly over the prescribed layers. The estimate for $E_3(T)$ retains the original input size $n$.
\section{Quotient-lifting incidence estimates}\label{sec:quotient}
We develop signed incidence bounds for lifting popular product layers through quotient fibres. Product multiplicities and averaged collisions give two complementary lifting estimates for Section~\ref{sec:four}; Cartesian-grid rich-line bounds handle products of differences with independent inputs.

\begin{lemma}[Signed quotient incidence]\label{lem:quotient-incidence}
Let $W\subset\mathbb R$ be finite and nonempty, put $H_+=W+W$, $H_-=W-W$, and write $M_\pm=|H_\pm|$. Let $Q\subset\mathbb R^\times$ satisfy $|Q|\le |W|^2$. For $\epsilon\in\{-1,1\}$, suppose that $\Omega_q\subset H_\epsilon\times H_-$ and
$q(x+\epsilon y)\in H_\epsilon$ for every $(x,y)\in\Omega_q$. Then
\[
 \sum_{q\in Q}|\Omega_q|\ll |Q|^{2/3}U_\epsilon^2,
 \qquad U_-=M_-,\quad U_+=(M_+^2M_-)^{1/3}.
\]
\end{lemma}
\begin{proof}
Assume $Q\ne\varnothing$. In each encoding, the point-line incidence determines the original triple $(q,x,y)$, so the incidence count bounds the number of admissible triples.

For $\epsilon=-1$, put the point $(u,v)=(q^{-1},y)$ in $Q^{-1}\times H_-$ and use the line
\[
 v=x-zu,\qquad (z,x)\in H_-\times H_-.
\]
The incidence equation is exactly $q(x-y)=z$. Szemer\'edi--Trotter gives
\[
 \ll |Q|^{2/3}M_-^2+|Q|M_-+M_-^2.
\]
Since $1\le |Q|\le M_-^2$, the two lower-order terms are absorbed by the main term.

For $\epsilon=1$, the equation is $q(x+y)=z$. One encoding uses points $(q^{-1},x)\in Q^{-1}\times H_+$ and lines
\[
 v=zu-y,\qquad (z,y)\in H_+\times H_-.
\]
It gives the upper bound
\[
 \ll |Q|^{2/3}M_+^{4/3}M_-^{2/3}+|Q|M_++M_+M_-.
\]
A second encoding uses points $(q^{-1},y)\in Q^{-1}\times H_-$ and lines
\[
 v=zu-x,\qquad (z,x)\in H_+\times H_+,
\]
and gives
\[
 \ll |Q|^{2/3}M_+^{4/3}M_-^{2/3}+|Q|M_-+M_+^2.
\]
When $M_-\le M_+$, we use the first encoding: its point term is absorbed using $|Q|\le M_-^2$, and its line term using $|Q|\ge1$ and $M_-\le M_+$. When $M_->M_+$, we use the second encoding: its point term is absorbed using $|Q|\le M_+^2$ and $M_-\le M_+^2$, and its line term using $|Q|\ge1$ and $M_->M_+$. Since $M_\pm\ge |W|$ and $M_-\le |W|^2$, the assumption $|Q|\le |W|^2$ supplies all the size conditions used above. This proves the lemma.
\end{proof}

\begin{lemma}[Popular quotient-fibre lifting]\label{lem:lift}
Let $S,X\subset\mathbb R^\times$, $SX\subset W$, and $C\subset W$ be finite nonempty sets. Write $s=|S|$, $t=|X|$, $c=|C|$. There are a quotient layer $Q\subset S/S$, a multiplicity $\tau$, and popular product layers $P_q\subset S_qX$ ($q\in Q$), where $S_q=\{u\in S:qu\in S\}$, such that, with $b=\min_{q\in Q}|P_q|\glog t$, for either $U=M_-$ or $U=(M_+^2M_-)^{1/3}$, where $M_\pm=|W\pm W|$, one has
\[
U^6E_3(C)\glog E_2^\times(S)t^2b^2c^6.
\]
\end{lemma}
\begin{proof}
For $q\in S/S$, put $S_q=\{u\in S:qu\in S\}$. Select a dyadic quotient layer $Q$ on which $|S_q|\sim\tau$ and
$|Q|\tau^2\glog E_2^\times(S)$. For each $q\in Q$, choose a significant product layer $P_q\subset S_qX$ of size $b_q$ and multiplicity comparable to its dyadic level, and let $b=\min_{q\in Q}b_q$. The popular-product estimate then gives
\[
 b_q\glog\max\{t,\tau\},\qquad E_3(P_q)\llog\frac{b_q^5}{\tau t}.
\]
For $\epsilon\in\{-1,1\}$ let
\[
 \Omega_q=\{(z_1+\epsilon a,z_2-a):z_1,z_2\in P_q,\ a\in C\}.
\]
The common-centre collision identity and H\"older show that
\[
 |\Omega_q|\ge
 \frac{b_q^4c^2}{E_3(P_q)^{2/3}E_3(C)^{1/3}}
 \glog b_q^{2/3}\tau^{2/3}t^{2/3}c^2E_3(C)^{-1/3}.
\]
Each $z\in P_q$ has $z,qz\in W$, so $\Omega_q\subset H_\epsilon\times H_-$ and $q(x+\epsilon y)\in H_\epsilon$. Also $|Q|\le s^2\le |W|^2$. Since $b=\min b_q$, summing over $q$ and applying Lemma~\ref{lem:quotient-incidence}, followed by cubing, gives
\[
 U^6E_3(C)\glog |Q|\tau^2t^2b^2c^6\glog E_2^\times(S)t^2b^2c^6.
\]
All fibre multiplicities are bounded by the original input sizes, so the logarithmic losses are uniform in $q$.
\end{proof}

\begin{lemma}[Good-multiplier lifting]\label{lem:good-multiplier-lift}
Suppose $S\subset\mathbb R^\times$, $T,C,W\subset\mathbb R$ are finite nonempty sets, $ST\subset W$, $T$ contains a nonzero element, and $C\subset W$. Put $s=|S|$, $t=|T|$, $c=|C|$ and $J=J_2(S;C,T)$. There is $S_0\subset S$ with $|S_0|\ge s/2$ such that, for either $U=U_\epsilon$ as in Lemma~\ref{lem:quotient-incidence},
\begin{equation}\label{eq:good-multiplier-lift}
 U^6\glog \frac{|S_0/S_0|s^3t^{12}c^6}{J^3}
 \glog \frac{s^7t^{12}c^6}{E_2^\times(S)J^3}.
\end{equation}
\end{lemma}
\begin{proof}
For $u\in S$, put $J_u=\sum_d w_T(d)^2w_C(ud)$. By averaging, there is a subset $S_0\subset S$ on which $J_u\le2J/s$. For each $q\in S_0/S_0$, choose $u,qu\in S_0$ and consider
$(t_1,t_2,a)\mapsto(ut_1+\epsilon a,ut_2-a)$.
Its collision count is $J_u$ by Lemma~\ref{lem:common-centre-collision}; its image therefore has size $\gg st^4c^2/J$. The same $S_0$ works for both signs. The hypotheses of Lemma~\ref{lem:quotient-incidence} hold because $uT,quT\subset W$ and $C\subset W$, and $|S_0/S_0|\le s^2\le |W|^2$ by fixing a nonzero element of $T$. Applying Lemma~\ref{lem:quotient-incidence} and cubing yields the first inequality in \eqref{eq:good-multiplier-lift}. Cauchy--Schwarz also gives
$|S_0/S_0|E_2^\times(S_0)\ge |S_0|^4\gg s^4$, while $E_2^\times(S_0)\le E_2^\times(S)$. This proves the second inequality.
\end{proof}

\begin{lemma}[Enlarged quotient fibres]\label{prop:fibre-lift}
Let $A,B\subset\mathbb R^\times$ be finite nonempty sets, $n=|A|$, $m=|B|$, $W=AB$, $h=|W|$ and $\rho=h/\sqrt{nm}$. Put $M_\pm=|W\pm W|$. Then, for either $U=M_-$ or $U=(M_+^2M_-)^{1/3}$,
\[
 U\glog(nm)^{5/6}\rho^{1/18}.
\]
\end{lemma}
\begin{proof}
Choose a significant product layer $P\subset W$ of size $p$ and multiplicity $\nu$ with $p\nu\glog nm$, and put $r=p/\sqrt{nm}\le\rho$. Define
$e_A=n^3/E_2^\times(A)$, $e_B=m^3/E_2^\times(B)$ and $e=e_Ae_B$. By popular-product control and the mixed multiplicative second-energy identity,
\begin{equation}\label{eq:fibre-global}
 E_3(P)\llog p^5/(nm),\qquad e\llog r^2.
\end{equation}
Indeed, $E_2^\times(A,B)\glog(nm)^2/p$ and
$E_2^\times(A,B)\le(E_2^\times(A)E_2^\times(B))^{1/2}$.

Fix one orientation $(S,X)=(A,B)$ or $(B,A)$, and write $s=|S|$, $t=|X|$, $e_S=s^3/E_2^\times(S)$. In the quotient layer used in Lemma~\ref{lem:lift}, $|Q|\tau\le s^2$, so $\tau\glog s/e_S$. With centre $C=P$, Lemma~\ref{lem:lift} and \eqref{eq:fibre-global} give
\begin{equation}\label{eq:fibre-large}
 U^6\glog e_S^{-1}s^4t^3b^2p,
\end{equation}
where $b=\min_{q\in Q}|P_q|$ is the minimum size of the selected popular product layers.

Choose $q_0$ with $|P_{q_0}|=b$. The popular-product graph gives $T\subset X$, $|T|\approx t$, with $E_3(T)\llog b^2t^2/\tau$. By Lemma~\ref{lem:avg}, with centre $W$,
\[
 J_2(S;W,T)\llog h^{4/3}s^{2/3}b^{4/3}t^{4/3}\tau^{-2/3}
       +hbt^2\tau^{-1/2}+hst^2.
\]
The first term dominates the other two. Their respective ratios to it are
$h^{1/3}s^{2/3}b^{1/3}t^{-2/3}\tau^{-1/6}$ and
$h^{1/3}s^{-1/3}b^{4/3}t^{-2/3}\tau^{-2/3}$, and are bounded up to logarithmic factors because $h\ge s,t$, $\tau\le s$, and $b\glog\max(t,\tau)$. Apply Lemma~\ref{lem:good-multiplier-lift} and use $\tau\glog s/e_S$ to obtain
\begin{equation}\label{eq:fibre-small}
 U^6\glog e_S^{-1}s^4t^8h^2b^{-4}.
\end{equation}
Taking the weighted geometric mean of \eqref{eq:fibre-large} and \eqref{eq:fibre-small}, with weights $2/3$ and $1/3$, eliminates $b$ and gives
$U^6\glog (st)^4(tph)^{2/3}e_S^{-1}$.
Taking sixth roots and then the geometric mean of the estimates from the two orientations gives
\[
 U\glog(nm)^{5/6}\rho^{1/9}r^{1/9}e^{-1/12}
 \glog(nm)^{5/6}\rho^{1/18},
\]
where we used $e\llog r^2\le\rho^2$. The logarithmic losses are uniform across the quotient fibres.
\end{proof}

\begin{proof}[Proof of the independent-input difference estimate in Theorem~\ref{thm:productsums}]
It suffices to take $S\subset\mathbb R^\times$ of size $m$, $T\subset\mathbb R$ of size $n\ge2$, and put $M=|S(T-T)|$. Define $G(\lambda)$ to count triples $(a,b,c)\in T^3$ with $a,b\ne c$ and $(a-c)/(b-c)=\lambda$. We first show that
\[
 \sum_{\lambda}G(\lambda)^2\ll n^4\log(2+n).
\]
If two triples $(a,b,c)$ and $(a',b',c')$ contribute to the same term $G(\lambda)^2$, then
\[
 (a-c)(b'-c')=(a'-c')(b-c).
\]
Equivalently,
\[
 (a'-b')c+(b-a)c'=a'b-ab',
\]
so the three grid points
\[
 P=(a,a'),\qquad P'=(b,b'),\qquad R=(c,c')
\]
are collinear. If $P=P'$, then $a=b$ and $a'=b'$, so $\lambda=1$; this case contributes at most $G(1)^2\le n^4$. Otherwise $a\ne b$: if $a=b$, the defining relation forces $\lambda=1$ and hence $a'=b'$. The line $PP'$ is therefore nonvertical. A line containing $r$ grid points contributes at most $r^3$ ordered triples $(P,P',R)$ with $P\ne P'$. Summing dyadically and applying Lemma~\ref{lem:grid-rich-lines} bounds the remaining contribution by $O(n^4\log(2+n))$.

Since $\sum_{\lambda}G(\lambda)=n(n-1)^2$, Cauchy--Schwarz shows that there are $\gg n^2/\log(2+n)$ distinct directions represented by nonzero vectors $(a-c,b-c)$.

Put $H=S(T-T)$ and $R(q)=r_{S/S}(q)$. Let $\Lambda$ be the set of directions just obtained, and fix one nonzero representative vector $(a_\lambda-c_\lambda,b_\lambda-c_\lambda)$ for each $\lambda\in\Lambda$. For each quotient $q\in S/S$, set $S_q=\{s\in S:qs\in S\}$ and let
\[
 \Omega_q=\{(s(a_\lambda-c_\lambda),s(b_\lambda-c_\lambda)):
          s\in S_q,\ \lambda\in\Lambda\}.
\]
Distinct directions and nonzero representatives ensure that these vectors are all distinct, so $|\Omega_q|=|\Lambda|R(q)\gg n^2R(q)/\log(2+n)$. Every $(x,y)\in\Omega_q$ satisfies $x,y,q(x-y)\in H$, since $s,qs\in S$ and $a_\lambda,b_\lambda,c_\lambda\in T$. Since $T$ has at least two elements, it contains a nonzero difference $d$, and $Sd\subset H$ shows that $M\ge m$. For any $Q\subset S/S$, represent the relation $q(x-y)=z$ as an incidence between the point $(q^{-1},y)\in Q^{-1}\times H$ and the line
\[
 v=x-zu,\qquad (z,x)\in H\times H.
\]
This incidence encoding is injective. Szemer\'edi--Trotter gives
\[
 \sum_{q\in Q}|\Omega_q|\ll |Q|^{2/3}M^2+|Q|M+M^2
 \ll |Q|^{2/3}M^2,
\]
where the linear terms are absorbed because $1\le |Q|\le |S|^2\le M^2$. Therefore
\[
 \sum_{q\in Q}R(q)\ll C_0|Q|^{2/3},\qquad C_0=M^2n^{-2}\log(2+n).
\]
Taking $Q=\{q:R(q)>u\}$ gives $|Q|\ll C_0^3u^{-3}$. Integrating this tail after splitting at $u$ yields
$E_2^\times(S)\ll um^2+C_0^3/u$. Taking $u=C_0^{3/2}/m$ gives
\[
 E_2^\times(S)\ll mM^3n^{-3}\log^{3/2}(2+n).
\]

For the lower bound, put $T_c=(T-c)\setminus\{0\}$. Since $ST_c\subset H$, Cauchy--Schwarz and the definition of $G$ give
\[
 \frac{m^2(n-1)^2}{M}\le\frac1n\sum_{c\in T}E_2^\times(S,T_c)
 =\frac1n\sum_qR(q)G(q)
 \ll n\big(E_2^\times(S)\log(2+n)\big)^{1/2}.
\]
Thus $M^2E_2^\times(S)\gg m^4n^2/\log(2+n)$. Combining the two energy estimates gives $M\gg nm^{3/5}\log^{-1/2}(2+n)$. If $S$ contains zero and a nonzero element, delete zero; this changes the size by at most a factor two.
\end{proof}

\section{Three-variable expanders}\label{sec:abc}
We prove Theorem~\ref{thm:abc} and the three-variable part of Theorem~\ref{thm:feedback-new}. A one-sided control decomposition handles independent inputs; for a common input, restricted-output growth supplies a larger product layer and stronger uniform exponents.

\subsection*{One-sided control and three-variable expansion}
\begin{proof}[Proof of Theorem~\ref{thm:abc}]
Use the equivalent power-image formulation from the introduction. For positive inputs and nonzero $a,b,c,\lambda$, put $M=|A^aB^b+\lambda A^c|$. Apply \eqref{eq:bloom-dec-new} on $\log A$ with $f(t)=e^{ct}$. It gives $U,V\subset\log A$ of sizes comparable to $n$, and, with $\kappa=\kappa(V)$, the sets $S=e^{aV}$ and $X_0=\lambda e^{cU}$ satisfy
\[
 E_3^\times(S)\llog n^4\kappa,\qquad
 \kappa(X_0)\llog (n\kappa)^{-1}.
\]
Put $B'=B^b$. In logarithmic coordinates the product representation function of $SB'$ is the difference representation function of $aV$ and $-\log B'=-b\log B$. The control of $aV$ therefore gives
\[
 \sum_{z\in SB'}r_{SB'}(z)^3
 =E_3(aV,-b\log B)\ll\kappa n^2m^2.
\]
Choose a dyadic product layer $P\subset SB'$ of size $p$ and multiplicity $\nu$ with $p\nu\glog nm$. Then $p\nu^3\llog\kappa n^2m^2$, and $\nu\le\min(n,m)$. Thus
\begin{equation}\label{eq:abc-layer-one}
 p\glog\max\{n,m,(nm/\kappa)^{1/2}\},\qquad
 \kappa(P)\llog p/(nm),\qquad E_3(P)\llog p^5/(nm),
\end{equation}
where the last two estimates follow from \eqref{eq:popular-product-control}.

Apply Lemmas~\ref{lem:double} and \ref{lem:mixed} to $X_0$ and $P$, using their actual control parameters and taking the target set as $H$. Since $X_0+P$ lies in the target, the resulting subsets $X,Y$ of sizes comparable to $n,p$ satisfy
\begin{align*}
 E_2(X,Y)&\llog n^{-34/27}m^{-65/54}\kappa^{-37/54}p^{73/54}M^{20/9},\\
 E_{12/7}(X)&\llog n^{-13/21}m^{-25/21}\kappa^{-20/21}p^{-10/21}M^{20/7}.
\end{align*}
Using \eqref{eq:mixed-energy} in the first estimate gives
\begin{equation}\label{eq:abc-one-mixed}
 M\glog n^{88/87}m^{65/174}\kappa^{37/174}p^{35/174}.
\end{equation}
Interpolation in the second gives $F(X)\llog n^{1/9}m^{-5/9}\kappa^{-4/9}p^{-2/9}M^{4/3}$. The affine family $\Lcal(S,X)$ maps $B'$ into the target. By Lemma~\ref{lem:affweighted},
\[
 \Ea(\Lcal(S,X))\lesssim n^{37/9}m^{-5/9}\kappa^{2/9}p^{-2/9}M^{4/3}+n^5.
\]
Lemma~\ref{lem:afftransfer} therefore gives either $M\glog m^2$, $M\glog nm^{2/3}$, or
\begin{equation}\label{eq:abc-one-aff}
 M\glog n^{35/39}m^{23/39}\kappa^{-2/39}p^{2/39}.
\end{equation}
The same estimates, including the affine alternatives, hold for any significant product layer of $S B'$ or of $S B_0'$ with $B_0'\subset B'$ of size $\gg m$: the layer bounds in \eqref{eq:abc-layer-one} remain valid, and the affine family still acts on the full $B'$. In the last case, insert $p\glog(nm/\kappa)^{1/2}$ into \eqref{eq:abc-one-mixed} and \eqref{eq:abc-one-aff}, obtaining
\[
 M\glog n^{129/116}m^{55/116}\kappa^{13/116},\qquad
 M\glog n^{12/13}m^{8/13}\kappa^{-1/13}.
\]
The geometric mean with weights $116/285,169/285$ gives $M\glog nm^{53/95}$. When $n\le m$, instead insert $p\glog m$ and use weights $116/597,481/597$ to get $M\glog n^{183/199}m^{125/199}$. Both exceptional estimates dominate these two bounds when $n\le m$. For $n\ge m$, $nm^{2/3}$ dominates $nm^{53/95}$ and the $m^2$ exception gives the stated truncation.

For the repeated-factor expression $A^aB^b+\lambda A^a$, replacing the inputs by $A^a$ and $B^b$ reduces the powers to $a=b=c=1$, with $\lambda\ne0$ unchanged. Use the same one-sided decomposition with $T=e^U$ and centre $\lambda T$. Suppose $n\le m^2$. Lemma~\ref{lem:avg} gives
\[
 J_2(B;\lambda T,T)\llog n^{10/3}m^{2/3}\kappa^{-2/3}+n^{7/2}\kappa^{-1/2}+mn^3.
\]
The middle term is absorbed by the first under $n\le m^2$, since their ratio is
\[
 \frac{n^{7/2}\kappa^{-1/2}}{n^{10/3}m^{2/3}\kappa^{-2/3}}
 =\left(\frac{n\kappa}{m^4}\right)^{1/6}\le m^{-1/3}.
\]
In the first term of Lemma~\ref{lem:feedback}, the remaining two summands of $J_2$ give the two terms below. The second term of the feedback inequality is absorbed using $M\ge n$ and $n\le m^2$. Thus
\begin{equation}\label{eq:abc-one-feedback}
 F(T)\llog (n^{2/3}m^{-1/3}\kappa^{-1/3}+n^{1/2}m^{-1/6})M^{2/3}.
\end{equation}
If the first term in \eqref{eq:abc-one-feedback} is dominant, combine $n^2p^2/M\llog E_2(\lambda T,P)\le F(T)E_3(P)^{1/3}$ with \eqref{eq:abc-layer-one}. This gives
\begin{equation}\label{eq:abc-repeated-direct}
 M\glog nm^{2/5}\kappa^{1/5}p^{1/5}.
\end{equation}
The affine family $\Lcal(S,\lambda T)$, using Lemmas~\ref{lem:affweighted} and \ref{lem:afftransfer}, gives
\begin{equation}\label{eq:abc-repeated-aff}
 M\glog n^{10/11}m^{7/11}\kappa^{-1/11},
\end{equation}
except for $M\glog m^2$ or $M\glog nm^{2/3}$. Here $\Ea(\Lcal(S,\lambda T))\lesssim n^{14/3}m^{-1/3}\kappa^{1/3}M^{2/3}+n^5$. Both bounds apply to any significant layer formed using a comparable-size subset of the second multiplicative input, since the feedback and affine estimates use the full second input. Insert $p\glog(nm/\kappa)^{1/2}$ in the mixed bound and combine with weights $10/21,11/21$ to obtain $M\glog nm^{4/7}$. When $n\le m$, inserting $p\glog m$ instead and combining with weights $5/16,11/16$ gives $M\glog n^{15/16}m^{5/8}$. The two exceptions dominate both bounds in this range.

If instead the second term of \eqref{eq:abc-one-feedback} dominates, then
\[
 n^2p^2/M\llog F(T)E_3(P)^{1/3}
\]
gives $M\glog n^{11/10}m^{3/10}p^{1/5}$. For $n\le m$, insert $p\glog m$ and take the minimum of this branch and the preceding branch. For $n\ge m$ the first term of \eqref{eq:abc-one-feedback} already dominates the second, since their ratio is $(n/m)^{1/6}\kappa^{-1/3}\ge1$. This proves the truncated repeated-factor estimate when $m\le n\le m^2$.

In both the repeated-factor and general-power cases, for $n\ge m$ the elementary ST estimate $M\gg n\sqrt m$ follows from the $n^2$ distinct lines $y=sx+t$, with $s\in A^a$, $t\in\lambda A^c$, and the point set $B^b\times(A^aB^b+\lambda A^c)$. The $n^2m$ incidences are distinct. The main term gives $M\gg n\sqrt m$, while the linear terms give $M\gg n^2$ or force $m=O(1)$. If $n>m^2$, this elementary bound also suffices for the repeated-factor truncation. This proves both size ranges for positive inputs.

For the repeated-factor statement over arbitrary real inputs, first restrict each input to a nonzero-sign subset of comparable size and reflect these subsets to positive sets. Depending on the signs, an overall reflection reduces the restricted expression to $A_+B_++A_+$ or $A_+B_+-A_+$, both covered by the argument with a nonzero centre coefficient. Changing $n$ and $m$ by absolute factors does not affect the estimates; in particular, the two branches agree up to constants at $n=m$. If a retained size is bounded, fixing a nonzero factor or varying the intercept gives the claimed bound directly.

The additional lower bound $m$ in the branches with $n\le m$ follows by fixing $a_0\ne0$ and $a_1$ in $A$: both $a_0B+a_1\subset AB+A$ and, for positive inputs, $a_0^\alpha B+\sigma a_1\subset A^\alpha B+\sigma A$ are affine images of $B$ of size $m$.
\end{proof}

\subsection{Common-input three-variable expansion}

\begin{proof}[Proof of the three-variable assertions of Theorem~\ref{thm:feedback-new}]
Let $A\subset\R_{>0}$ have size $N\ge2$. For $M=|A^aA^b+\lambda A^c|$ use the decomposition in the preceding proof with $f(t)=e^{ct}$, logarithmic companion $V\subset\log A$, and $\kappa=\kappa(V)$. Let $\beta=17/29$ for general powers and $\beta=3/5$ when $b=-a$. Apply Lemma~\ref{lem:significant-restricted} to $aV,bV$ and exponentiate. The resulting product layer $P$ in $e^{aV}e^{bV}$ has size $p$ and multiplicity $\nu$ satisfying
\begin{equation}\label{eq:strong-layer-common}
 p\nu\glog N^2,\qquad p\glog N\kappa^{-\beta}.
\end{equation}
Both scaled sets have control $\kappa$, and the difference case corresponds exactly to $b=-a$. The bounds in \eqref{eq:abc-layer-one} hold with $n=m=N$: the second multiplicative input has been restricted to $e^{bV}$ of size comparable to $N$, and popular-product control applies to the same layer. The affine family continues to act on the full set $A^b$.

When $c=a$ and $n=m=N$, the first term in \eqref{eq:abc-one-feedback} is dominant. Equations \eqref{eq:abc-repeated-direct} and \eqref{eq:abc-repeated-aff} give, upon using \eqref{eq:strong-layer-common},
\[
 M\glog N^{8/5}\kappa^{(1-\beta)/5},\qquad M\glog N^{17/11}\kappa^{-1/11},
\]
where the second bound holds outside the stronger $N^{5/3}$ and $N^2$ alternatives. Taking the weighted geometric mean with weights $5/(16-11\beta)$ and $11(1-\beta)/(16-11\beta)$ eliminates $\kappa$ and gives
\[
 M\glog N^{(25-17\beta)/(16-11\beta)}.
\]
For general powers, use \eqref{eq:abc-one-mixed} and \eqref{eq:abc-one-aff} with $n=m=N$. Substituting \eqref{eq:strong-layer-common} gives
\[
 M\glog N^{46/29}\kappa^{(37-35\beta)/174},\qquad
 M\glog N^{20/13}\kappa^{-2(1+\beta)/39},
\]
with the same affine exceptions. The two powers of $\kappa$ have opposite signs, so a weighted geometric mean eliminates them and yields
\[
 M\glog N^{4(77-43\beta)/(199-113\beta)}.
\]
For $\beta=17/29$ the two resulting exponents are $436/277$ and $3004/1925$; for $\beta=3/5$ they are $74/47$ and $64/41$. All four are less than $5/3$, so the affine exceptions suffice. Only logarithmic losses occur. In particular, no second-energy estimate with a small-power loss is needed for these three-variable bounds.

For the real-input bounds for $AA+\lambda A$ and $A/A+\lambda A$, restrict to a nonzero-sign subset of comparable size and take absolute values. The product and quotient of two elements from that subset are positive, and restoring the additive sign changes only the coefficient. The restricted output lies in the original one. Bounded sizes, including the zero singleton in the product case, are immediate.
\end{proof}

\section{Products of sums: a unified proof}\label{sec:productsums}
In this section, we prove the expansion estimates for products of sums in Theorems~\ref{thm:productsums} and~\ref{thm:feedback-new}.

\begin{lemma}[Common-input decomposition]\label{lem:control-decomp-multi}
Let $A\subset\mathbb R_{>0}$ have size $N\ge1$, and let $a,b,c,\lambda,\mu\ne0$. Put $Q=|A/A|$ and $h=\min(|AA|,Q)$. There are sets $S\subset A^a$, $X\subset\lambda A^b$, $Y\subset\mu A^c$ of sizes $\sim N$ and a parameter $\kappa\in(0,1]$ such that
\begin{align}
 E_3(X),E_3(Y)&\llog N^3\kappa^{-1},& E_3^\times(S)&\llog N^4\kappa,\label{eq:dec-third-new}\\
 E_2^\times(S)&\ll_\varepsilon N^{3+\varepsilon}\kappa^{27/50},\label{eq:dec-second-new}\\
 E_{3/2}^\times(S)^{2/3}&\ll_\varepsilon N^{5/3+\varepsilon}\kappa^{9/50},\label{eq:dec-frac1-new}\\
 E_{3/2}^\times(S)^{2/3}&\llog N^{1/3}h^{4/3}\kappa.\label{eq:dec-frac2-new}
\end{align}
In addition, $\kappa\gg N^2/h^2$ and $Q\gg N\kappa^{-1/2}$.
\end{lemma}
\begin{proof}
Apply Bloom's decomposition \eqref{eq:bloom-dec-new} separately to $\log A$, using $e^{bt}$ and $e^{ct}$, to obtain pairs $(U_b,V_b)$ and $(U_c,V_c)$. Choose $V\in\{V_b,V_c\}$ of smaller control $\kappa=\kappa(V)$ and put
$S_0=e^{aV}$, $X=\lambda e^{bU_b}$ and $Y=\mu e^{cU_c}$. For $i=b,c$, the choice of $V$ gives $\kappa\le\kappa(V_i)$, so the decomposition bounds $\kappa(e^{iU_i})\lesssim (N\kappa(V_i))^{-1}\le (N\kappa)^{-1}$ are valid with the same parameter $\kappa$. Nonzero dilations preserve control, giving the two additive third-moment estimates in \eqref{eq:dec-third-new}. Also $E_3^\times(S_0)=E_3(V)\le\kappa N^4$. Since $\kappa\ge |V|^{-1}\ge N^{-1}$, Bloom's estimate \eqref{eq:bloom-second-new} gives \eqref{eq:dec-second-new} for $S_0$, with an arbitrarily small power loss in $N$. The inequality $E_{3/2}^\times(S_0)^{2/3}\le (|S_0|^2 E_2^\times(S_0))^{1/3}$ then gives \eqref{eq:dec-frac1-new}.

For the lower bound on $\kappa$, if $h=Q$ use $E_3(V,V)$, while if $h=|AA|$ use $E_3(V,-V)$. In either case the first moment and H\"older give a lower bound $\gg N^6/h^2$, whereas the defining control inequality gives the upper bound $\kappa |V|^4\le\kappa N^4$. Thus $\kappa\gg N^2/h^2$, and consequently $Q\gg N\kappa^{-1/2}$.

For \eqref{eq:dec-frac2-new}, apply Lemma~\ref{lem:double} to $(V,V)$ if $h=|AA|$, or to $(V,-V)$ if $h=Q$, using the corresponding full sumset or difference set as $H$. The refined first input $V_1\subset V$ has size $\gg N$ and satisfies
\[
 E_{12/7}(V_1)^{7/10}\ll h^2\kappa^{3/2}N^{-1/10}.
\]
Interpolation gives
$E_{3/2}(V_1)^{2/3}\le N^{2/5}E_{12/7}(V_1)^{7/15}
\llog N^{1/3}h^{4/3}\kappa$.
Take $S=e^{aV_1}$. All previous upper bounds persist by monotonicity. We keep the original $\kappa=\kappa(V)$ rather than reoptimising after refinement.
\end{proof}

\subsection{Four common estimates}
We derive the inequalities needed to eliminate the control parameter. Write
\[
 M=|A^a(\lambda A^b+\mu A^c)|,\quad
 L=|\lambda A^b+\mu A^c|,\quad
 Q=|A/A|,\quad h=\min(|AA|,Q),
\]
and assume $N$ is larger than a fixed absolute constant. Let $S,X,Y,\kappa$ be given by Lemma~\ref{lem:control-decomp-multi}; in particular $X+Y$ contains a nonzero element. Put
$e=E_{3/2}^\times(S)^{2/3}$ and $F(Z)=E_{3/2}(Z)^{2/3}$.

First, Lemma~\ref{lem:fractionaloutput} and \eqref{eq:dec-third-new} give
\begin{equation}\label{eq:ps-feedback-one}
 F(Z)\llog N^{1/3}\kappa^{-1/2}(LM)^{1/3},\qquad Z=X,Y.
\end{equation}
A second feedback estimate comes from the nonzero differences of $Z$: they contribute at least $|Z|(|Z|-1)\gg N^2$ to $E_{3/2}(Z)$, whereas the zero difference contributes only $|Z|^{3/2}$. Thus a nonzero dyadic difference layer of size $d$ and multiplicity $\Delta$ can be chosen with $d\Delta^{3/2}\approx E_{3/2}(Z)\gg N^2$ up to logarithms. Since $\Delta\le |Z|\le N$ and $d\Delta^3\le E_3(Z)\lesssim N^3/\kappa$, we get $d\glog N^{1/2}$ and, by dividing $(d\Delta^{3/2})^2$ by $d\Delta^3$, also $d\glog N\kappa$. Thus
\[
 Qd\glog\max\{N^{3/2}\kappa^{-1/2},N^2\kappa^{1/2}\}\ge N^{7/4}.
\]
If $M\le N^{17/10}$, then $M\lesssim Qd\lesssim M^4$, since $M\ge L\ge N$, $Qd\le N^4$, and $Qd\glog N^{7/4}$. Apply Lemma~\ref{lem:twofactor} with the full outer set $A^a$, whose quotient set has cardinality $Q$, and with $H$ equal to the full target. The layer has $d^{2/3}\Delta\approx F(Z)$, and the mixed third moment is at most $E_3(Z)^{2/3}E_3(Z')^{1/3}\lesssim N^3/\kappa$, where $Z'$ is the other additive input. This yields
\begin{equation}\label{eq:ps-feedback-two}
 F(Z)\llog N^{1/2}\kappa^{-1/2}Q^{-1/6}M^{2/3},\qquad Z=X,Y.
\end{equation}

Combining the direct-collision estimate with Lemmas~\ref{lem:weightedgeneral} and~\ref{lem:directcollision} gives
\begin{equation}\label{eq:ps-direct-mother}
 \frac{N^6}{M}\llog N^{4/3}e\max\{F(X),F(Y)\}+N^4.
\end{equation}
Since $E_1^\times(S)=|S|^2$ and $|S|,|X|,|Y|\le N$, both $W_1(S,X)$ and $W_1(S,Y)$ satisfy this upper bound, as does their geometric mean. If the $N^4$ term dominates, it gives $M\glog N^2$; otherwise it is absorbed into the main term. Combining \eqref{eq:ps-direct-mother} with \eqref{eq:ps-feedback-one} or, when $M\le N^{17/10}$, with \eqref{eq:ps-feedback-two}, gives
\begin{align}
 M&\glog N^2\quad\text{or}\quad M^4L\glog N^{13}\kappa^{3/2}e^{-3},\label{eq:ps-mother-one}\\
 M&\glog N^2\quad\text{or}\quad M\glog N^{5/2}Q^{1/10}\kappa^{3/10}e^{-3/5}.
 \label{eq:ps-mother-two}
\end{align}
In this size range, the affine family $\mathcal H(S,X)$ also maps $Y$ into the target. Lemmas~\ref{lem:affweighted}, \ref{lem:afftransfer} and \eqref{eq:ps-feedback-two} give
\begin{equation}\label{eq:ps-affine-mother}
 M\glog\min\{N^{5/3},N^{3/2}Q^{1/22}\kappa^{-1/22}\}.
\end{equation}
Indeed, the affine family has $\sim N^2$ maps and its energy satisfies
\[
 \Ea(\mathcal H(S,X))\lesssim N^{9/2}\kappa^{1/6}Q^{-1/6}M^{2/3}+N^5.
\]
If the $N^5$ term dominates, affine transfer gives $M\glog N^{5/3}$; its $N^2$ exception is stronger. Otherwise rearrangement gives $M^{11/9}\glog N^{11/6}\kappa^{-1/18}Q^{1/18}$, which is the second branch of \eqref{eq:ps-affine-mother}. We shall also use the unrestricted collinear estimate
\begin{equation}\label{eq:ps-collinear-mother}
 M\glog N^3 E_2^\times(S)^{-1/2},
\end{equation}
which follows from \eqref{eq:colweighted} and direct collisions.

\subsection{Proof of the products-of-sums bounds}
\begin{proof}[Proof of the remaining products-of-sums assertions of Theorems~\ref{thm:productsums} and~\ref{thm:feedback-new}]
The case of bounded $N$ is immediate. For positive inputs, use the power-image formulation above. For general real inputs, put $A_*=A\setminus\{0\}$ and choose a sign $\sigma\in\{-1,1\}$ such that $B=\{\sigma x:x\in A_*,\ \sigma x>0\}$ has size at least $(N-1)/2$. Apply Lemma~\ref{lem:control-decomp-multi} to $B$ with unit powers and coefficients, obtaining $S_B,X_B,Y_B\subset B$. Take $S=\sigma S_B$ for the product output and $S=(\sigma S_B)^{-1}$ for the quotient output; in either case put $X=\sigma X_B$, $Y=\sigma Y_B$. Then $X,Y\subset A$, $|S|,|X|,|Y|\sim N$, and $S(X+Y)$ is contained in the original target. Reflection preserves additive energies, and both reflection and inversion preserve multiplicative energies. Since $|BB|\le |AA|$ and $|B/B|\le Q$, all four energy bounds hold with the original $N,h$, as does $\kappa\gg |B|^2/\min(|BB|,|B/B|)^2\gg N^2/h^2$.

Apply the fractional-output, collision and affine estimates to the refined sets, using the original output sizes for $L$ and $M$. For the two-factor estimate, retain the refined additive inputs but use the full multiplier set $A_*$ or $A_*^{-1}$ and the original target $H$. Both multiplier sets have quotient set $A_*/A_*$, of size $Q$ or $Q-1$, since only the zero quotient is lost. This retains the original $Q$ up to constants, even if the fixed-sign subset has a much smaller quotient set. Thus all four estimates hold with the original parameters, subject to the size conditions stated in the corresponding lemmas. In either case $M\ge L\ge N$ by fixing a nonzero multiplier.

The bound $M^4Lh^2\glog N^{10}$ holds without a size restriction. It follows from \eqref{eq:ps-mother-one} and the elementary interpolation estimate $e\llog N^{5/3}\kappa^{1/6}$: outside the $M\glog N^2$ alternative it gives $M^4L\glog N^8\kappa$, and $\kappa\gg N^2/h^2$. The alternative suffices since $L,h\ge N$.

Recall that $N\le h\le Q\le N^2$, $Q/h\le N$ and $L\ge N$. The right-hand sides in \eqref{eq:main-two} are at most $N^{29/18}$ and $N^{17/10}$, respectively. If $M\ge N^{17/10}$, the two bounds in \eqref{eq:main-two} follow immediately. The common-input bound also follows, since its largest possible exponent is $291/178$; likewise, the largest exponent in the joint target \eqref{eq:joint-col-main} is $3754/267<8(17/10)+1$. For the remaining estimates we may therefore work in the range $M<N^{17/10}$. If the direct-collision alternative $M\glog N^2$ occurs, it likewise suffices for all these conclusions. We may therefore assume the nontrivial alternative in each direct-collision estimate.

To prove the two estimates in \eqref{eq:main-two}, first use the elementary interpolation bound
$e\llog N^{5/3}\kappa^{1/6}$, which follows from $E_1^\times(S)\le N^2$ and $E_3^\times(S)\llog N^4\kappa$. The second mother inequality \eqref{eq:ps-mother-two} then gives
\[
 M\glog N^{3/2}Q^{1/10}\kappa^{1/5}.
\]
Combining this estimate with the nonexceptional branch of \eqref{eq:ps-affine-mother}, using weights $5/27$ and $22/27$, eliminates $\kappa$ and yields
$M\glog N^{3/2}Q^{1/18}$. The $N^{5/3}$ affine exception is stronger because $Q\le N^2$. The same direct estimate and $\kappa\gg N^2/h^2$ give
$M\glog N^{19/10}Q^{1/10}h^{-2/5}$; the $N^2$ exception dominates this target. This proves \eqref{eq:main-two}.

For the stronger common-input bound, \eqref{eq:dec-frac2-new} gives $e\llog N^{1/3}h^{4/3}\kappa$. The second mother inequality \eqref{eq:ps-mother-two} gives, outside its $N^2$ exception,
\[
 M\glog N^{23/10}Q^{1/10}h^{-4/5}\kappa^{-3/10}.
\]
A second estimate follows from \eqref{eq:dec-frac1-new}, which gives $e\ll_\varepsilon N^{5/3+\varepsilon}\kappa^{9/50}$, so \eqref{eq:ps-mother-two} gives
\[
 M\gg_\varepsilon N^{3/2-\varepsilon}Q^{1/10}\kappa^{24/125}.
\]
Taking their weighted geometric mean, with weights $1/8$ and $7/8$, gives
\begin{equation}\label{eq:ps-common-85}
 M\gg_\varepsilon N^{8/5-\varepsilon}(Q/h)^{1/10}\kappa^{261/2000}.
\end{equation}
On the other hand, \eqref{eq:ps-collinear-mother} and \eqref{eq:dec-second-new} give
\[
 M\gg_\varepsilon N^{3/2-\varepsilon}\kappa^{-27/100}.
\]
Combining this estimate with \eqref{eq:ps-common-85}, using weights $60/89$ and $29/89$, eliminates $\kappa$ and proves
\begin{equation}\label{eq:ps-common-main}
 M\gg_\varepsilon N^{279/178-\varepsilon}(Q/h)^{6/89}.
\end{equation}

For the joint bound, \eqref{eq:ps-mother-one} and \eqref{eq:dec-frac1-new} yield
$M^4L\gg_\varepsilon N^{8-\varepsilon}\kappa^{24/25}$ outside the $N^2$ exception. The collinear bound above implies
$\kappa\gg_\varepsilon(N^{3/2-\varepsilon}/M)^{100/27}$. Substitution gives
$M^{68/9}L\gg_\varepsilon N^{40/3-\varepsilon}$, since $(24/25)(100/27)=32/9$. Combining this with the $4/9$ power of \eqref{eq:ps-common-main} proves \eqref{eq:joint-col-main}; the exponents are $40/3+(4/9)(279/178)=3746/267$ and $(4/9)(6/89)=8/267$. The $N^2$ exception is stronger than the target. In all estimates with an arbitrary $\varepsilon>0$, use \eqref{eq:bloom-second-new} with a sufficiently small positive loss depending on $\varepsilon$; the finitely many logarithmic factors and fixed multiples of that loss in the exponents are absorbed in $N^\varepsilon$.
\end{proof}

\section{Sums and differences of products}\label{sec:four}
We complete the proof of Theorem~\ref{thm:four}.

\subsection*{A common multiplicative factor}
\begin{proof}[Proof of the common-factor and product-size bounds in Theorem~\ref{thm:four}]
Delete zero from the inputs, and replace $Y$ by $-Y$ when treating the minus sign. Denote the retained sizes by $m,n,k$, put $M=\card{SX+SY}$, $h=\card{SX}$, $\ell=\card{SY}$, and assume $n\ge k$ by symmetry. The original output contains the restricted output. Each input loses at most half its elements, and deleting zero removes at most one product value; hence the lower bound changes by at most an absolute factor. Let $G=m^{3/5}(nk)^{2/5}(h\ell)^{1/10}$. If $n\ge G$ there is nothing to prove; otherwise, writing $u=h/n$, $v=\ell/k$, we have $1\le u,v\le m$ and $n/k<m^{6/5}(uv)^{1/5}$. Every $x\in X$ has $m$ distinct representations $x=(sx)s^{-1}$ in $(SX)S^{-1}$. Lemma~\ref{lem:prodcontrol} thus gives $E_3(X)\llog h^2n^2/m$, and the same argument gives $E_3(Y)\llog\ell^2k^2/m$. Apply Theorem~\ref{thm:effective-energy} first with outer set $S$, input $X$ and centre $SY$. Since $E_3(X)\llog h^2n^2/m$, it remains to compare the two auxiliary entries of $K_{\rm eff}$ with $h^2n^2/m$. The third auxiliary term is absorbed because
\[
 \frac{h^2n^2/m}{n^3\sqrt{m/\ell}}
 =\frac{h^2}{nm}\sqrt{\frac{\ell}{m}}\ge1,
\]
using $h^2\ge mn$ and $\ell\ge m$. For the second auxiliary entry, the assumptions $n<G$ and $1\le u=h/n,v=\ell/k\le m$ imply $h\ell/n^2=uvk/n\ge m^{-6/5}$, whence
\[
 \frac{h^2n^2/m}{n^6/(\ell^2m^4)}
 =m^3\left(\frac{h\ell}{n^2}\right)^2\ge m^{3/5}.
\]
Consequently $K_{\rm eff}\llog h^2n^2/m$, and
\[
 M\glog\min\{F_T,m\ell,\ell n\},
 \qquad F_T=m^{3/5}\ell^{3/5}h^{-2/5}n^{4/5}.
\]
Interchanging $X,Y$ gives $E_3(Y)\llog\ell^2k^2/m$. The second auxiliary entry is absorbed since
\[
 \frac{\ell^2k^2/m}{k^6/(h^2m^4)}
 =\frac{h^2\ell^2m^3}{k^4}\ge m^3,
\]
using $h\ell\ge nk\ge k^2$. The third auxiliary term is absorbed because
\[
 \frac{\ell^2k^2/m}{k^3\sqrt{m/h}}
 =\frac{\ell^2\sqrt h}{m^{3/2}k}\ge1,
\]
using $\ell^2\ge mk$ and $h\ge m$. Thus
\[
 M\glog\min\{F_U,mh,hk\},
 \qquad F_U=m^{3/5}h^{3/5}\ell^{-2/5}k^{4/5}.
\]
The linear terms $\ell n$ and $hk$ are at least $F_T$ and $F_U$, respectively. Indeed,
\[
 \frac{F_T}{\ell n}=\frac{m^{3/5}}{(h\ell)^{2/5}n^{1/5}}\le1,
 \qquad
 \frac{F_U}{hk}=\frac{m^{3/5}}{(h\ell)^{2/5}k^{1/5}}\le1,
\]
using $h,\ell\ge m$. Thus
\[
 M\glog\min(F_T,m\ell),\qquad M\glog\min(F_U,mh).
\]
If both $F_T,F_U$ occur, their geometric mean is $G$. If $mh$ occurs, it suffices since $G\le m^{4/5}\sqrt{nk}\le mn\le mh$. In the remaining case $m\ell$ and $F_U$ occur. Since $M\ge n$ by fixing a nonzero multiplier and a summand, the geometric mean with weights $3/10,1/2,1/5$ gives
\[
 (m\ell)^{3/10}F_U^{1/2}n^{1/5}
 =G(h/n)^{1/5}\ge G.
\] This proves the common-factor estimate. Taking $X=Y=A$, $S=B$ gives the repeated-product assertion.
\end{proof}

\subsection*{An arbitrary additive centre}
\begin{proof}[Proof of \eqref{eq:arbitrary-centre-main}]
Use fixed nonzero-sign subsets of $A,B$ of comparable sizes. Apply \eqref{eq:bloom-dec-new} independently in their logarithmic coordinates with the exponential function. Let $V_A,V_B$ be the logarithmic companions, with $\kappa=\kappa(V_A)$ and $\eta=\kappa(V_B)$, and let $T_A\subset A,T_B\subset B$ be the corresponding additive subsets (with signs restored). Thus $E_3(T_A)\llog n^3/\kappa$ and $E_3(T_B)\llog m^3/\eta$. Keep the centre $C$ unchanged. Put $A^\times=A\setminus\{0\}$, $B^\times=B\setminus\{0\}$ and $M=|AB+C|$. The retained multiplicative inputs have sizes comparable to $n,m$, since $n,m\ge2$. Since $B^\times T_A+C\subset AB+C$, we may apply Theorem~\ref{thm:effective-energy} with $B^\times$ as outer set and $T_A$ as input; the effective parameter can be estimated using $n,m$ up to absolute constants. Since $c\ge n\ge m$, $n\le m^2$ and $\kappa\le1$, the other two entries in the effective parameter satisfy
\[
 \frac{n^6}{c^2m^4}\le n^3\le n^3/\kappa,
 \qquad n^3\sqrt{m/c}\le n^3/\kappa.
\]
Thus $K_{\rm eff}\llog n^3/\kappa$, and Theorem~\ref{thm:effective-energy} then gives
\[
 M\glog\min\{c^{3/5}n^{3/5}m^{2/5}\kappa^{1/5},mc,cn\}.
\]
The first entry is no larger than either linear entry, since
\[
 \frac{c^{3/5}n^{3/5}m^{2/5}\kappa^{1/5}}{mc}
 \le n^{1/5}m^{-3/5}\le m^{-1/5},\qquad
 \frac{c^{3/5}n^{3/5}m^{2/5}\kappa^{1/5}}{cn}
 \le m^{2/5}n^{-4/5}\le m^{-2/5}.
\]
Hence $M\glog c^{3/5}n^{3/5}m^{2/5}\kappa^{1/5}$. Since $A^\times T_B+C\subset AB+C$, exchanging the two inputs, with $A^\times$ as outer set and $T_B$ as input, gives $K_{\rm eff}\llog m^3/\eta$: indeed $m^6/(c^2n^4)\le1$ and $m^3\sqrt{n/c}\le m^3$. The same theorem then yields
\[
 M\glog c^{3/5}n^{2/5}m^{3/5}\eta^{1/5}.
\]
Its linear branches are no smaller, because
\[
 \frac{c^{3/5}n^{2/5}m^{3/5}\eta^{1/5}}{mc}
 \le m^{-2/5},\qquad
 \frac{c^{3/5}n^{2/5}m^{3/5}\eta^{1/5}}{cn}
 \le m^{3/5}n^{-1}\le m^{-2/5}.
\]
Here $\kappa$ and $\eta$ are the control parameters of the original logarithmic companion sets.

Now fix $0\le\delta\le10^{-4}$, and let $h_\delta=h_\delta(A,B)$ denote the minimum size of a set $H_0\subset AB$ that contains at least $(1-\delta)nm$ product representations. The fixed-sign subsets have sizes at least $n/4,m/4$, and hence $|V_A|\ge n/8$, $|V_B|\ge m/8$. At most $\delta nm\le64\delta |V_A||V_B|$ companion pairs are omitted. Restrict $H_0$ to the relevant product sign and take logarithms of absolute values to obtain $H$, with $|H|\le h_\delta$. A companion sum lies outside $H$ precisely when the corresponding signed product lies outside $H_0$. As $64\delta\le0.0064<1/100$, Corollary~\ref{cor:asymmetric-control} applied to $(V_B,V_A)$ gives
\[
 h_\delta\gg n^{50/87}m^{37/87}\kappa^{-65/174}\eta^{-37/174}.
\] Combine the two bounds for $M$ with weights $65/102,37/102$. Their control factor is $(\kappa^{65/174}\eta^{37/174})^{29/85}$, whence
\begin{align*}
 M&\glog c^{3/5}n^{269/510}m^{241/510}
       (n^{50/87}m^{37/87}/h_\delta)^{29/85}\\
  &=c^{3/5}n^{123/170}m^{21/34}h_\delta^{-29/85}.
\end{align*}
Replacing $C$ by $-C$ gives the estimate with the opposite sign. In the bounded-size cases, the sign and companion-size restrictions, together with $n\le m^2$, bound the original input sizes; the trivial estimate $M\ge c$ then suffices. Thus the stated arbitrary-centre bound holds with $h_\delta$ in place of $h=|AB|$, and in particular with $h$ itself.

\end{proof}
\subsection*{Joint and asymmetric product-set expansion}
\begin{proof}[Proof of the difference and joint bounds in Theorem~\ref{thm:four}]
We first assume that $A$ and $B$ are nonzero, with $n=|A|\ge m=|B|\ge2$. Put $W=AB$, $h=|W|$, $R=h/n$, $\rho=h/\sqrt{nm}$, $M_\pm=|W\pm W|$ and $Z=(M_+^2M_-)^{1/3}$. In the argument below $U$ denotes either $M_-$ or $Z$. Choose a significant product layer $P\subset W$ of size $p$ and multiplicity $\nu$ with $p\nu\glog nm$; then $p\glog n$ and $E_3(P)\llog p^5/(nm)$. Lemma~\ref{prop:fibre-lift} gives the symmetric bound $U\glog(nm)^{5/6}\rho^{1/18}$, with no restriction on the ratio $n/m$.

Put $r=\max\{1,p/n\}$. Apply the popular-product graph to the chosen layer $P$, with multiplier set $B$ and input $A$. It gives $T\subset A$ with $|T|\approx n$ and $E_3(T)\llog p^2n^2/m\le n^4r^2/m$. For $C=P$ or $C=W$, write $c=|C|$. Lemma~\ref{lem:avg} and $E_2(T)\le nE_3(T)^{1/2}$ give
\[
 J_2(B;C,T)\llog c^{4/3}n^{8/3}r^{4/3}
       +cn^3m^{-1/2}r+cmn^2
 \llog c^{4/3}n^{8/3}r^{4/3}.
\]
Indeed, the ratios of the second and third terms to the first are
\[
 (n/c)^{1/3}m^{-1/2}r^{-1/3},
 \qquad (n/c)^{1/3}(m/n)r^{-4/3},
\]
respectively. Both ratios are bounded up to logarithmic factors, since $c\glog n$, $n\ge m$ and $r\ge1$.

Apply Lemma~\ref{lem:good-multiplier-lift} with multiplier set $B$, input $T$ and centre $C$. This gives $S_0\subset B$ with $|S_0|\ge m/2$. The first bound of \eqref{eq:good-multiplier-lift} gives
$U^6\glog |S_0/S_0|m^3n^{12}c^6/J_2(B;C,T)^3$, using $|T|\approx n$.
Next apply Lemma~\ref{lem:lift} with the same $S_0$, input $A$ and centre $P$. Since the minimum fibre-layer size is $\glog n$, we have $U^6 E_3(P)\glog E_2^\times(S_0)n^4p^6$. Multiplying and using $|S_0/S_0|E_2^\times(S_0)\ge|S_0|^4\gg m^4$ gives
\[
 U^{12}\glog \frac{m^7n^{16}c^6p^6}{J_2(B;C,T)^3E_3(P)}
 \glog n^9m^8c^2pr^{-4}.
\]
Since $p\glog n$ and $r=\max\{1,p/n\}$, we have $p\approx nr$. Taking twelfth roots, first with $c=p$ and then with $c=h=nR$, yields
\[
 U\glog nm^{2/3}r^{-1/12},\qquad
 U\glog nm^{2/3}R^{1/6}r^{-1/4}.
\]

Finally, apply Theorem~\ref{thm:control} with the actual control of $P$, using $\kappa(P)\lesssim p/(nm)$. This gives $U\glog nm^\alpha r^{1-\alpha}$, where $\alpha=149/248$ for $U=M_-$ and $\alpha=(2(17/29)+149/248)/3=4251/7192$ for $U=Z$. The latter follows because $P\subset W$, so both control bounds apply. For $b=1/12$ or $1/4$, interpolate with weights $b/(1-\alpha+b)$ and $(1-\alpha)/(1-\alpha+b)$ on the control and asymmetric bounds, respectively. This cancels the $r$-powers and gives
\[
 U\glog nm^{(8-7\alpha)/(13-12\alpha)},
 \qquad
 U\glog nm^{(8-5\alpha)/(15-12\alpha)}
 R^{(1-\alpha)/(6(1-\alpha+1/4))}.
\]
Substituting the two values of $\alpha$ yields exactly the exponents in \eqref{eq:main-minus} and \eqref{eq:main-joint}. For general real inputs, delete zero to obtain $A',B'$ of sizes $n',m'$ and product-set size $h'$. Since $n,m\ge2$, we have $n'\ge n/2$, $m'\ge m/2$ and $h'\ge h-1\ge h/2$. Thus $R'=h'/n'$ and $\rho'=h'/\sqrt{n'm'}$ are comparable to $R,\rho$. Keep the original orientation, since $n'\ge m'/2$ suffices for the error estimates and the popular layer still has size $\glog n'$. Since the retained outputs lie in the original outputs, all estimates transfer to the original parameters up to absolute constants. If the retained smaller set has bounded size, so does $B$; then the claimed bounds are $O(n)$ because $R\le m$, $\rho\le\sqrt{nm}$. Fixing a nonzero element of $B$ gives $|AB|\ge n$, hence $M_\pm\ge n$. This completes the proof.
\end{proof}

\section{Concluding remarks}
The exponents obtained in this paper may admit further improvements within the present framework. In particular, refinements of the fractional-energy and weighted collision estimates, together with a more efficient combination of additive and multiplicative control, may lead to further quantitative gains. It would be interesting to determine the limits of this approach.

\section*{Declaration of AI use}
The main ideas and mathematical approach were developed by the author. ChatGPT (GPT-6.2, OpenAI) was used to assist in exploring possible approaches, developing and refining proofs, checking mathematical arguments, and revising the manuscript. The author takes full responsibility for the mathematical results and the final content of the paper.

\end{document}